\pdfoutput=1
\documentclass[12pt,reqno]{amsart}
\usepackage[letterpaper,margin=1in,footskip=0.25in]{geometry}
\usepackage{mathrsfs}
\usepackage{amssymb}
\usepackage{mathtools}
\usepackage{tikz-cd}
\usepackage{enumitem}
\usepackage{stackrel}
\PassOptionsToPackage{pdfusetitle,colorlinks}{hyperref}
\usepackage{bookmark}
\hypersetup{
  linkcolor={red!70!black},
  citecolor={green!70!black},
  urlcolor={teal!90!black}
}
\usepackage{stmaryrd}

\newtheorem{theorem}{Theorem}[section]
\newtheorem{lemma}[theorem]{Lemma}
\newtheorem{proposition}[theorem]{Proposition}\newtheorem{proposition-definition}[theorem]{Proposition-Definition}
\newtheorem{corollary}[theorem]{Corollary}

\theoremstyle{definition}
\newtheorem{definition}[theorem]{Definition}

\newtheorem{remark}[theorem]{Remark}

\newtheorem{example}[theorem]{Example}

\newcommand{\rleftarrows}{\mathrel{\raise.75ex\hbox{\oalign{%
  $\hfil\scriptstyle\relbar$\cr
  \vrule width0pt height.5ex$\scriptstyle\smash\leftarrow$\cr}}}}
\newcommand{\rightlarrows}{\mathrel{\raise.75ex\hbox{\oalign{%
  $\scriptstyle\rightarrow$\hfil\cr
  $\scriptstyle\vrule width0pt height.5ex\relbar$\cr}}}}
\newcommand{\Rrelbar}{\mathrel{\raise.75ex\hbox{\oalign{%
  $\scriptstyle\relbar$\cr
  \vrule width0pt height.5ex$\scriptstyle\relbar$}}}}

\makeatletter
\def\rightleftarrowsfill@{\arrowfill@\rleftarrows\Rrelbar\rightlarrows}
\newcommand{\xrightleftarrows}[2][]{\ext@arrow 3399\rightleftarrowsfill@{#1}{#2}}
\makeatother

\DeclareFontFamily{U}{BOONDOX-cal}{\skewchar\font=45 }
\DeclareFontShape{U}{BOONDOX-cal}{m}{n}{
  <-> s*[1.05] BOONDOX-r-cal}{}
\DeclareFontShape{U}{BOONDOX-cal}{b}{n}{
  <-> s*[1.05] BOONDOX-b-cal}{}
\let\mathscr\relax
\DeclareMathAlphabet{\mathscr}{U}{BOONDOX-cal}{m}{n}
\SetMathAlphabet{\mathscr}{bold}{U}{BOONDOX-cal}{b}{n}
\DeclareMathAlphabet{\mathbscr}{U}{BOONDOX-cal}{b}{n}

\newcommand{\sO}{\mathcal{O}}

\newcommand{\bbA}{\mathbb{A}}

\newcommand{\bbC}{\mathbb{C}}
\newcommand{\bbF}{\mathbb{F}}

\newcommand{\bbH}{\mathbb{H}}

\newcommand{\bbP}{\mathbb{P}}
\newcommand{\bbQ}{\mathbb{Q}}

\newcommand{\bbZ}{\mathbb{Z}}

\renewcommand{\div}{\text{div}}

\DeclareMathOperator{\Ab}{Ab}
\DeclareMathOperator{\alg}{alg}

\DeclareMathOperator{\Pic}{Pic}
\DeclareMathOperator{\coker}{coker}
\DeclareMathOperator{\im}{im}

\DeclareMathOperator{\codim}{codim}
\DeclareMathOperator{\cont}{cont}

\DeclareMathOperator{\exc}{exc}
\DeclareMathOperator{\id}{id}

\DeclareMathOperator{\pr}{pr}
\DeclareMathOperator{\Spec}{Spec}
\DeclareMathOperator{\Supp}{Supp}

\DeclareMathOperator{\character}{char}

\DeclareMathOperator{\CH}{CH}
\DeclareMathOperator{\Gal}{Gal}
\DeclareMathOperator{\cl}{cl}

\DeclareMathOperator{\nr}{nr}
\DeclareMathOperator{\tors}{tors}

\DeclareMathOperator{\Shv}{Shv}
\DeclareMathOperator{\R}{R}
\DeclareMathOperator{\cd}{cd}
\DeclareMathOperator{\Rep}{Rep}

\DeclareMathOperator{\res}{res}
\DeclareMathOperator{\tf}{tf}

\DeclareMathOperator{\Tor}{Tor}
\DeclareMathOperator{\Corr}{Corr}

\newcommand{\eqnum}{\refstepcounter{equation}\textup{\tagform@{\theequation}}}

\begin{document}
\title[On Galois Descent of Chow Groups over Finite Fields]{On Galois Descent of Chow Groups over Finite Fields}
\author[Man Yi Kwok]{Man Yi Kwok}
\address{Institute of Algebraic Geometry, Leibniz University Hannover}
\email{kwok@math.uni-hannover.de}

\date{November 8th, 2026}

\makeatletter
  \hypersetup{
    pdfauthor=,
    pdfsubject=\@subjclass,
    pdfkeywords=\@keywords
  }
\makeatother

\begin{abstract}
Let $X$ be a smooth projective variety over a finite field $k$. If $X_{\overline{k}}$ admits a $c$-decomposition of the diagonal with coefficients in $\bbZ_\ell$, then we relate the kernel and cokernel of $\CH^i(X)\to \CH^i(X_{\overline{k}})^{\Gal(\overline{k}/k)}$ to Schreieder's refined unramified cohomology. This generalises a result of Pirutka \cite{Pirutka} who proved the case $c=1$ under the stronger assumption that $X_{\overline{k}}$ is rational.
\end{abstract}

\maketitle
\section{Introduction}\label{intro}
Let $X$ be a variety over a perfect field $k$. Write $G= \Gal(\overline{k}/k)$ and $\overline{X}=X_{\overline{k}}$. We have a natural base change map $\varphi^i \colon \CH^i(X) \to \CH^i(\overline{X})^G$. If $X$ is smooth, proper, geometrically integral, and admits a $k$-rational point, then $\varphi^i$ is an isomorphism for $i=0,1$. However, Pirutka \cite{Pirutka} showed that $\varphi^2$ is not necessarily surjective even if $k$ is a finite field. She related the $\ell$-primary torsion part (where $\ell$ is a prime invertible in $k$) of $\coker(\varphi^2)$ to the unramified cohomology $H^3_{\nr}(X,\bbQ_\ell / \bbZ_\ell(2))$, and further constructed an example with non-vanishing $H^3_{\nr}(X,\bbQ_\ell / \bbZ_\ell(2))$. Her proof relied on a computation of spectral sequence of \'etale motivic cohomology in \cite{Kahn}. In this paper, we provide a new proof of Pirutka's result upon a weaker assumption that $\overline{X}$ admits a decomposition of the diagonal with coefficients in $\bbZ_\ell$, and generalise the result to higher codimension cycles.

As in \cite[\S 3.2]{voisin}, we generalise the notion of a decomposition of the diagonal as follows: an equi-dimensional algebraic $k$-scheme $X$ is said to admit a $c$-decomposition of the diagonal if
$$[\Delta_X]= \Gamma_0 + \Gamma_1 + \cdots + \Gamma_{c-1} + \Gamma'\in \CH^{\dim X}(X\times_k X),$$
where for each $i=0, \ldots, c-1$, $\Gamma_i$ is supported in some $D_i\times W_i$ with $\dim D_i=\dim X - i$ and $\dim W_i=i$, and $\Gamma'$ is supported in some $D'\times X$ with $\dim D'\leq \dim X - c$. For instance, any cellular variety admits a $(\dim X)$-decomposition of the diagonal, and a smooth quadric defined by a smooth quadratic form of Witt index $c$ admits a $c$-decomposition of the diagonal (see \S \ref{cellular}). For a prime $\ell$, we say $X$ admits a $c$-decomposition of the diagonal with coefficients in $\bbZ_\ell$ if the above decomposition takes place in $\CH^{\dim X}(X\times_k X)\otimes \bbZ_{\ell}$ instead. For $c=1$, this means the torsion order $\Tor(X)$ is a positive integer coprime to $\ell$.
\begin{theorem}[Theorem \ref{main cokernel}]\label{intro cokernel}
Let $X$ be a smooth projective variety over a finite field $k$, and $\ell$ a prime invertible in $k$. Suppose $\overline{X}$ admits a $c$-decomposition of the diagonal with coefficients in $\bbZ_\ell$. Then for all $i\leq c+1$, there is a natural isomorphism
$$\coker(\varphi^i\colon\CH^i(X) \to \CH^i(\overline{X})^G)[\ell^{\infty}]\simeq H^{2i-1}_{i-2, \nr}(X,\bbQ_\ell / \bbZ_\ell(i)).$$
\end{theorem}
Here $H^i_{j, \nr}(X,\bbQ_\ell / \bbZ_\ell(n))$ denotes the refined unramified cohomology defined in \cite{Refined} (see \S \ref{refined unramified cohomology}), a generalisation of the traditional unramified cohomology in the sense that $H^i_{0,\nr}=H^i_{\nr}$. In particular, we obtain the following generalisation of \cite[Theorem 2.1]{Pirutka}.
\begin{corollary}\label{intro c=1 example}
Let $X$ be a smooth projective variety over a finite field $k$, and $\ell$ a prime invertible in $k$. If $\overline{X}$ admits a decomposition of the diagonal with coefficients in $\bbZ_\ell$ (e.g. if $\overline{X}$ is retract rational), then there is a natural isomorphism
$$\coker(\varphi^2\colon\CH^2(X) \to \CH^2(\overline{X})^G)[\ell^{\infty}]\simeq H^3_{\nr}(X,\bbQ_\ell / \bbZ_\ell(2)).$$
\end{corollary}
We investigate the kernel of $\varphi^i$ similarly.
\begin{theorem}[Theorems \ref{cl^2 inj} and \ref{main kernel}]\label{intro kernel}
Let $X$ be a smooth projective variety over a finite field $k$, and $\ell$ a prime invertible in $k$. Suppose $\overline{X}$ admits a $c$-decomposition of the diagonal with coefficients in $\bbZ_\ell$. Then for all $i\leq c+1$ there are natural isomorphisms
\begin{align*}
\ker(\varphi^i\colon \CH^i(X) \to \CH^i(\overline{X})^G)[\ell^{\infty}] & \simeq \ker(\cl^i_X\colon \CH^i(X)\otimes{\bbZ_\ell} \to H^{2i}(X_{\textrm{\'et}}, \bbZ_\ell(i))) \\
& \simeq \ker(\lambda^i_X\colon \CH^i(X)[\ell^{\infty}] \to H^{2i-1}(X_{\textrm{\'et}}, \bbQ_\ell / \bbZ_\ell(i))) \\
& \simeq H^{2i-2}_{i-3, \nr}(X,\bbQ_\ell / \bbZ_\ell(i)).
\end{align*}
\end{theorem}
Here $\lambda^i_X$ denotes the map constructed in \cite{bloch} that generalises Bloch's map \cite{original bloch} over algebraically closed fields. When $c=1$ and $i=2$, Theorem \ref{intro kernel} is a direct consequence of \cite[Theorem 6.8]{CTK13} and \cite[Theorem 4.2]{bloch}. The more interesting application is when $c=2$. One can compare the following corollary with \cite{H^4_nr over C} and \cite{Ma} which, for smooth projective varieties $X$ over $\bbC$, related the torsion part of $\textrm{Griff}^3_X\coloneqq \ker(\cl^3_X)/\sim_{\alg}$ to $H^4_{\nr}(X, \bbQ/\bbZ)$.
\begin{corollary}[Corollary \ref{main c=2}]\label{intro c=2 example}
Let $X$ be a smooth projective variety over a finite field $k$, and $\ell$ be a prime invertible in $k$. If $\overline{X}$ admits a $2$-decomposition of the diagonal with coefficients in $\bbZ_\ell$, then the following are equivalent:
\begin{enumerate}
\item $H^4_{\nr}(X, \bbQ_\ell/\bbZ_\ell(3))\neq 0$
\item The cycle class map $\cl^3_X\colon \CH^3(X)\otimes \bbZ_\ell\to H^6(X_{\textrm{\'et}}, \bbZ_\ell(3))$ is not injective.
\item Bloch's map $\lambda^3_X\colon \CH^3(X)[\ell^\infty]\to H^5(X_{\textrm{\'et}}, \bbQ_\ell/\bbZ_\ell(3))$ is not injective.
\item There exists a non-trivial $\ell$-primary torsion cycle $z\in \CH^3(X)$ such that $\overline{z}=0\in \CH^3(\overline{X})$.
\end{enumerate}
\end{corollary}

Our strategy is to relate the Chow groups to $\ell$-adic cohomology by cycle class maps, and then investigate the base change map on the cohomology side by Hochschild-Serre spectral sequence. Refined unramified cohomology appears as the kernel and cokernels of the cycle class maps computed in \cite{Refined}, and the $c$-decomposition of the diagonal condition gives cycle pullback actions on Chow groups and cohomologies. 

The structure of this paper is as follows. In \S \ref{prelim} we review the notions that are essential to this paper. Then we introduce the notion of a $c$-decomposition of the diagonal and discuss its properties in \S \ref{c-dec of diag}. \S \ref{Galois} discusses the Galois action on a smooth projective variety $X$ over finite field, which enables the computations of cycle class maps and base change maps of Chow groups in \S \ref{cycle class map} and \S \ref{galois descent of chow groups} respectively.

\section*{Acknowledgements}
The author is very grateful to her PhD advisor Stefan Schreieder for suggesting this project and his guidance on this paper. She would also like to thank Shun Ming Samuel Lee and Lin Zhou for valuable discussions. This work was funded by the Deutsche Forschungsgemeinschaft (DFG, German Research Foundation) — RTG 2965 — Project number 512730679.

\section*{AI statement}
The content of this paper is due to the author who wrote the first version without any assistance from artificial intelligence. ChatGPT Astra was used to proofread this version, which led to minor corrections. 

\section{Notions and Preliminaries}\label{prelim}
For an abelian group $A$ and a positive integer $\ell$, denote by $A[\ell]\coloneqq \{a\in A \mid \ell a=0\}$ the subgroup of $\ell$-torsion elements, and $A[\ell^\infty]\coloneqq \bigcup_rA[\ell^r]$ the subgroup of elements that are $\ell^r$ torsion for some $r\geq 1$. Further denote by $A_{\tors}$ the torsion subgroup of $A$, and set $A_{\tf}\coloneqq A/A_{\tors}$.

For a group $G$ and a $G$-module $M$, denote by $M^G\coloneqq \{m\in M \mid gm=m \textrm{ for all } g\in G\}$ the $G$-invariants, and $M_G\coloneqq M/\sim$ where $m\sim gm$ for any $m\in M, g\in G$ the $G$-coinvariants respectively.

An algebraic scheme is a separated scheme of finite type over a field, and a variety is an integral algebraic scheme. By open (resp. closed) subsets of a scheme we always mean Zariski open (resp. closed) subsets. For closed subsets, we also endow them with the corresponding closed subscheme structure. For an algebraic scheme $X$, define its dimension as the maximum of dimensions of its irreducible components. For an irreducible closed subset $Z\subseteq X$, the codimension of $Z$ is the dimension of the local ring $\sO_{X, \eta_Z}$. If $Z$ is not irreducible, its codimension is the minimum of codimension of its irreducible components. (Note that if $X$ is of pure-dimension $d$, then the codimension of $Z$ is simply $d-\dim(Z)$.)

Throughout this section, let $X$ be a dimension $d$ algebraic scheme over field $k$, and $\ell$ a prime invertible in $k$.

\subsection{(Pro-)\'etale cohomology} \label{sec:etale_coh}
In \cite{proetale}, Bhatt and Scholze defined pro-\'etale cohomology, where the pro-\'etale site $X_{\textrm{pro\'et}}$ is formed by weakly \'etale maps $U\to X$ (modulo cardinality issues). Let us denote
\begin{align*}
H^i(X, \bbZ/\ell^r(n)) &\coloneqq \R^i\Gamma(X_{\textrm{pro\'et}}, \mu_{\ell^r}^{\otimes n}) \\
H^i(X, \bbZ_\ell(n)) &\coloneqq \R^i\Gamma(X_{\textrm{pro\'et}}, \widehat{\bbZ}_\ell(n)) \\
H^i(X, \bbQ_\ell(n)) &\coloneqq H^i(X, \bbZ_\ell(n)) \otimes_{\bbZ_\ell}\bbQ_\ell \\
H^i(X, \bbQ_\ell/\bbZ_\ell(n))&\coloneqq \varinjlim_r H^i(X, \bbZ / \ell^r(n)).
\end{align*}
Here $\widehat{\bbZ}_\ell(n)\coloneqq \varprojlim_r \nu^* \mu_{\ell^r}^{\otimes n}$, where $\nu^*$ is the pullback along the natural map $ \nu\colon \Shv(X_{\textrm{pro\'et}}) \to \Shv(X_{\textrm{\'et}})$, cf. \cite[\S 5]{proetale}. In \cite[\S 6]{proetale}, one can see that $\widehat{\bbQ}_\ell(n)$ makes sense as an actual pro-\'etale sheaf, in the sense that $H^i(X, \bbQ_\ell(n))$ can be identified with $H^i(X_{\textrm{pro\'et}}, \widehat{\bbQ}_\ell(n))$. Taking quotient of sheaves in the abelian category $\Ab(X_{\textrm{pro\'et}})$, we see that $H^i(X, \bbQ_\ell/\bbZ_\ell(n))$ can also be identified with $H^i(X_{\textrm{pro\'et}}, \widehat{\bbQ}_\ell(n)/\widehat{\bbZ}_\ell(n))$. Therefore the above definitions are all actual pro-\'etale cohomology groups. By \cite[\S 5.6]{proetale}, these groups coincide with the continuous $\ell$-adic cohomology defined by Jannsen in \cite{Jannsen}.

Suppose $k$ is either finite or algebraically closed. Since $\ell$ is invertible in $k$ and scheme $X$ is finite type over $k$, Deligne's finiteness theorem in \cite{SGA} tells us that $H^i(X_{\textrm{\'et}}, \bbZ/\ell^r(n))$ are finite, so the above cohomology groups coincide with the usual $\ell$-adic cohomology, cf. \cite[p.208]{Jannsen}, which means
\begin{align*}
H^i(X, \bbZ/\ell^r(n)) &\simeq H^i(X_{\textrm{\'et}}, \mu_{\ell^r}^{\otimes n}) \\
H^i(X, \bbZ_\ell(n)) &\simeq H^i_{\cont}(X, (\bbZ / \ell^r(n))_r) \simeq \varprojlim_r H^i(X, \bbZ / \ell^r(n)).
\end{align*}
More generally, for a closed subset $Z\subset X$, let
\begin{align*}
H^i_Z(X, \bbZ/\ell^r(n)) &\coloneqq \R^i\Gamma_Z(X_{\textrm{pro\'et}}, \mu_{\ell^r}^{\otimes n}) \\
H^i_Z(X, \bbZ_\ell(n)) &\coloneqq \R^i\Gamma_Z(X_{\textrm{pro\'et}}, \widehat{\bbZ}_\ell(n))
\end{align*}
$H^i_Z(X, \bbQ_\ell(n)) \coloneqq H^i_Z(X, \bbZ_\ell(n)) \otimes_{\bbZ_\ell}\bbQ_\ell$ and $H^i_Z(X, \bbQ_\ell/\bbZ_\ell(n))\coloneqq \varinjlim_r H^i_Z(X, \bbZ / \ell^r(n))$ the cohomology with support in $Z$. Similar to the above, if $k$ is either finite or algebraically closed, they coincide with the ordinary $\ell$-adic cohomology. By \cite[Proposition 3.2]{Moving}, they satisfy the properties of a twisted cohomology theory in \cite[\S 3]{Moving}.

\subsection{Refined unramified cohomology}\label{refined unramified cohomology} Let us define the Borel-Moore (co)homology first. As in \cite[\S 6.1.4]{Refined}, define
\begin{align*}
H^i_{BM}(X, \bbZ/\ell^r(n)) &\coloneqq \R^{i-2d}\Gamma(X_{\textrm{pro\'et}}, \pi^!\mu_{\ell^r}^{\otimes (n-d)}) \\
H^i_{BM}(X, \bbZ_\ell(n)) &\coloneqq \R^{i-2d}\Gamma(X_{\textrm{pro\'et}}, \pi^!\widehat{\bbZ}_\ell(n-d)) 
\end{align*}
$H^i_{BM}(X, \bbQ_\ell(n)) \coloneqq H^i_{BM}(X, \bbZ_\ell(n)) \otimes_{\bbZ_\ell}\bbQ_\ell$ and $H^i_{BM}(X, \bbQ_\ell/\bbZ_\ell(n))\coloneqq \varinjlim_r H^i_{BM}(X, \bbZ / \ell^r(n))$, where $\pi\colon X\to \Spec k$ is the structure morphism. They satisfy the properties of a twisted Borel-Moore cohomology theory in \cite[\S 4]{Refined}, cf. \cite[Prop. 6.6]{Refined}.

Suppose $X$ is smooth and equi-dimensional, then for $A\in \{\bbZ/\ell^r, \bbZ_\ell, \bbQ_\ell, \bbQ_\ell/\bbZ_\ell\}$, the notions $H^i_{BM}(X, A(n))$ actually coincide with $H^i(X, A(n))$ above, cf. \cite[Lemma 6.5]{Refined}. More generally, for a smooth equi-dimensional algebraic scheme $X$ and a closed codimension $c$ subset $Z\subset X$, we have
$$H^i_{BM}(Z, A(n))=H^{i+2c}_Z(X, A(n+c)),$$
cf. \cite[\S B]{Moving}.

Despite its notion, Borel-Moore cohomology is actually a homology theory. In fact, by \cite[Proposition 5.2.6]{proetale}, we have $H^i_{BM}(X, \bbZ/\ell^r(n))=H_{2d-i}^{BM}(X, \mu_{\ell^r}^{\otimes (d-n)})$ where the latter group is the \'etale Borel-Moore homology. Therefore, if $k$ is either finite or algebraically closed, then we again have $H^i_{BM}(X, \bbZ_\ell(n))\simeq \varprojlim_rH_{2d-i}^{BM}(X, \mu_{\ell^r}^{\otimes (d-n)})$. Using cohomological notion for Borel-Moore homology is not standard, but it is convenient for us to define refined unramified cohomology below.

Refined unramified cohomology is introduced by Schreieder in \cite{Refined}. For an equi-dimensional algebraic scheme $X$, denote
$$F_jX\coloneqq \{x\in X \mid d-\dim\overline{\{x\}}\leq j\},$$
so we have a filtration $F_0X\subset F_1X\subset\cdots \subset X$, where $F_0X=\eta_X$ is the generic point of $X$ if $X$ is irreducible. For $A\in \{\bbZ/\ell^r, \bbZ_\ell, \bbQ_\ell, \bbQ_\ell/\bbZ_\ell\}$, write
$$H^i(F_jX, A(n))\coloneqq \varinjlim_{F_jX\subseteq U \textrm{ open}}H^i_{BM}(U, A(n)),$$
where $U\subseteq X$ runs through all open subsets such that $X\backslash U$ has codimension at least $j+1$. This gives, for any $j\geq 0$, a natural restriction map $H^i(F_{j+1}X, A(n))\to H^i(F_jX, A(n))$. The $j$-th refined unramified cohomology is then defined as
$$H^i_{j, \nr}(X, A(n))\coloneqq \im (H^i(F_{j+1}X, A(n))\to H^i(F_jX, A(n))).$$
This generalises the notion of (traditional) unramified cohomology in the sense that
$$H^i_{0, \nr}(X, \mu_{\ell^r}^{\otimes n})=H^i_{\nr}(k(X)/k, \mu_{\ell^r}^{\otimes n})$$
for smooth projective variety $X$, cf. \cite[\S 1.3]{Refined}. Therefore we simply denote $H^i_{\nr}(X, A(n))\coloneqq H^i_{0, \nr}(X, A(n))$. Conventionally we say $H^i_{j, \nr}(X, A(n))=0$ for $j<0$.

\subsection{Filtrations} \label{sec:filtration}
\sloppy Let $X$ be a smooth projective variety over field $k$. For $A\in \{\bbZ/\ell^r, \bbZ_\ell, \bbQ_\ell, \bbQ_\ell/\bbZ_\ell\}$, the coniveau filtration on $H^i(X, A(n))$ is defined as
$$N^cH^i(X, A(n)) \coloneqq  \varinjlim_{Z\subset X}\im(H^i_Z(X, A(n)) \xrightarrow{\iota_*} H^i(X, A(n)))$$
where $Z\subset X$ runs through all closed subsets of codimension at least $c$. We also have a strong coniveau filtration on $H^i(X, A(n))$, defined as
$$\widetilde{N}^cH^i(X, A(n)) \coloneqq  \varinjlim_{f\colon Y \to X}\im(H^{i-2c'}(Y, A(n-c')) \xrightarrow{f_*} H^i(X, A(n)))$$
where the direct limit runs through all $f\colon Y \to X$ such that $Y$ is a smooth projective $k$-variety of dimension $d-c'$ for $c'\geq c$. By taking $Z=f(Y)$, we have the inclusions
$$\widetilde{N}^cH^i(X, A(n))\subset N^cH^i(X, A(n))\subset H^i(X, A(n)).$$
We also need another special filtration on $H^i_{j, \nr}(X, A(n))$, cf. \cite[\S 5.1]{Refined}. For $m\geq j$, let
$$F^mH^i(F_jX, A(n))\coloneqq \im (H^i(F_mX, A(n)) \to H^i(F_jX, A(n))).$$
Then we define $G^m H^i(F_jX, \mu_{\ell^r}^{\otimes n})$ to be the preimage of $F^mH^{i+1}(F_jX, \bbZ_\ell(n))$ under the Bockstein map $\delta \colon H^i(F_jX, \mu_{\ell^r}^{\otimes n}) \to H^{i+1}(F_jX, \bbZ_\ell(n))$.

Also define $G^mH^i_{j, \nr}(X, \mu_{\ell^r}^{\otimes n})\coloneqq \im (G^mH^i(F_{j+1}X, \mu_{\ell^r}^{\otimes n}) \to H^i(F_jX, \mu_{\ell^r}^{\otimes n}))$, and finally,
$$G^mH^i_{j, \nr}(X, \bbQ_\ell/\bbZ_\ell(n))\coloneqq \varinjlim_{r}G^mH^i_{j, \nr}(X, \mu_{\ell^r}^{\otimes n}).$$
\subsection{Chow groups} \label{sec:chow_group}
Write $X_{(i)}\coloneqq \{x\in X \mid \dim\overline{\{x\}}=i\}$. Denote by $Z_i(X)\coloneqq \bigoplus_{x\in X_{(i)}}[x]\bbZ$ the free $\bbZ$-module generated by dimension $i$ cycles in $X$, and $\CH_i(X)\coloneqq Z_i(X)/ \sim_\textrm{rat}$ the dimension $i$ Chow group. Here we refer to \cite[\S 1.3]{Fulton} for the definition of rational equivalence. If $X$ has pure dimension $d$, write $X^{(i)}\coloneqq X_{(d-i)}$, $Z^i(X)\coloneqq Z_{d-i}(X)$ and $\CH^i(X)\coloneqq \CH_{d-i}(X)$.

Further denote $\CH^i(X)_{\bbZ_\ell}\coloneqq \CH^i(X) \otimes_\bbZ \bbZ_\ell$. Then there is a well-defined cycle class map
$$\cl^i_X\colon \CH^i(X)_{\bbZ_\ell} \to H^{2i}_{BM}(X, \bbZ_\ell (i))$$
which factors through $\CH^i(X)_{\bbZ_\ell} \to A^i(X)_{\bbZ_\ell}\coloneqq \CH^i(X)_{\bbZ_\ell}/N^{i-1}\CH^i(X)_{\bbZ_\ell} $, cf. \cite[\S 7]{Refined} for the definition.

Let $X$ and $Y$ be smooth projective equi-dimensional algebraic $k$-schemes with $\dim Y=d_Y$. For $A\in \{\bbZ/\ell^r, \bbZ_\ell, \bbQ_\ell, \bbQ_\ell/\bbZ_\ell\}$ and $c,i,j\geq 0$, any cycle $\Gamma\in Z^c(X\times Y)$ induces a pullback action
\begin{align*}
\Gamma^*\colon H^i(Y, A(n)) &\to H^{i+2c-2d_Y}(X, A(n+c-d_Y)) \\
\alpha &\mapsto (\pr_1)_*(\cl^c_{X\times Y}(\Gamma)\cup (\pr_2)^*\alpha) 
\end{align*}
which depends on the rational equivalence class of $\Gamma$ only. In fact, we also have a pullback action on refined unramified cohomology
\begin{align*}
\CH^c(X\times Y) \times H^i_{j, \nr}(Y, A(n)) &\to H^{i+2c-2d_Y}_{j+c-d_Y, \nr}(X, A(n+c-d_Y)) \\
([\Gamma], [\alpha]) &\mapsto  [\Gamma]^*[\alpha]
\end{align*}
by \cite[Corollary 6.8]{Moving}.

\subsection{Alteration}\label{alteration}
Let $X$ be a variety over a field $k$, and $\ell$ is a prime invertible in $k$. An \emph{alteration} is a proper, surjective, generically finite morphism $\tau\colon \widetilde{X}\to X$. By the work of de Jong and Gabber (cf. \cite[Theorem 2.1]{Gabber}), there always exists an alteration where $\widetilde{X}$ is smooth and quasi-projective over some finite field extension $k'$ of $k$. Furthermore, one can choose the degrees of $\tau$ and $k'/k$ to both be coprime to $\ell$. Such an alteration is called a \emph{prime-to-$\ell$ alteration}.

\section{Generalised Decomposition of the Diagonal}\label{c-dec of diag}
The idea of decomposition of the diagonal dates back to \cite{dec of diag}. The generalised notion is introduced by Paranjape and Laterveer in \cite{Paranjape} and \cite{Laterveer}. Here we adopt the notion from \cite[\S 3.2]{voisin} and call it \emph{$c$-decomposition of the diagonal}.
\begin{definition} \label{def:c_decomp_of_diag}
Let $X$ be an algebraic scheme of pure dimension $d$ over field $k$. It is said to admit a \emph{$c$-decomposition of the diagonal} if $[\Delta_X]$ can be expressed as a sum of cycle classes
$$[\Delta_X]= \Gamma_0 + \Gamma_1 + \cdots + \Gamma_{c-1} + \Gamma'\in \CH^d(X\times_k X)$$
where
\begin{enumerate}[label=(\alph*)]
\item for each $i=0, \ldots, c-1$, $\Gamma_i$ is supported in some $D_i\times W_i$ where $\codim_X(D_i)=\dim W_i=i$, and
\item $\Gamma'$ is supported in some $D'\times X$ where $\codim_X(D')\geq c$.
\end{enumerate}

\end{definition}
Conventionally we may say that every equi-dimensional algebraic scheme over $k$ admits a $0$-decomposition of the diagonal. It is also immediate from the definition that admitting a $c$-decomposition of the diagonal implies admitting a $(c-1)$-decomposition of the diagonal.
\begin{example}\label{standard dec of diag}
When $c=1$, this notion coincides with the usual decomposition of the diagonal for geometrically irreducible $X$. Admitting a $1$-decomposition of the diagonal is a stable birational invariant (cf. \cite[\S 7]{Unramified} for instance). 
\end{example}

Unlike the usual decomposition of the diagonal, for $c\geq 2$, admitting a $c$-decomposition of the diagonal is not a birational invariant, cf. Remark \ref{coniveau}(b). Therefore, even the class of schemes admitting a $2$-decomposition of the diagonal is much more restrictive. We have the following equivalent condition, first proved by Paranjape and Laterveer for rational coefficients:
\begin{proposition}\label{universal surjection}
Let $X$ be smooth projective variety over a field $k$. Then the following conditions are equivalent:
\begin{enumerate}
\item $X$ admits a $c$-decomposition of the diagonal.
\item For each $0\leq i\leq c-1$, there exists a dimension $i$ closed subset $W_i\subset X$ such that the pushforward $\CH_i((W_i)_K)\to \CH_i(X_K)$ is surjective for all field extension $K/k$.
\item For each $0\leq i\leq c-1$, there exists a dimension $i$ closed subset $W_i\subset X$ such that the pushforward $\CH_i((W_i)_K)\to \CH_i(X_K)$ is surjective for all finitely generated field extension $K/k$.
\end{enumerate}
\end{proposition}
\begin{proof}
$(1)\Rightarrow (2)$: By induction, it suffices to prove the existence of $W_{c-1}$. By a flat pullback, we have
$$[\Delta_{X_K}]= \Gamma_0 + \Gamma_1 + \cdots + \Gamma_{c-1} + \Gamma'\in \CH^d(X_K\times X_K)$$
too. Now consider the pushforward action on $\CH_{c-1}(X_K)$. By dimension reasons, $(\Gamma')_*=0$ and $(\Gamma_i)_*=0$ for all $0\leq i\leq c-2$. Therefore $\id=[\Delta_{X_K}]_*=(\Gamma_{c-1})_*$ on $\CH_{c-1}(X_K)$ is supported on $W_{c-1}\coloneqq \pr_2(\Supp(\Gamma_{c-1}))$ as desired.

$(2)\Rightarrow (3)$: Clear.

$(3)\Rightarrow (1)$: Let us induct on $c$ and suppose we have
$$[\Delta_X]= \Gamma_0 + \Gamma_1 + \cdots + \Gamma_{c-2} + \Gamma'\in \CH^d(X\times_k X).$$
Our goal is to decompose $\Gamma'$ into $\Gamma_{c-1}+\Gamma''$ where $\codim_X(\pr_1(\Supp(\Gamma'')))\geq c$. Write $\Gamma'=\sum_{j=1}^ra_j[Z_j]$ as the sum of prime cycles, and $D_j\coloneqq \pr_1(Z_j)$. Without loss of generality assume each of $D_j$ is of codimension equal to $c-1$. Consider the restriction of $[Z_j]$ under the map
$$\CH_d(D_j\times X)\xrightarrow{j^*} \varinjlim_{\emptyset\subset U\subset D_j} \CH_d(U\times X)\simeq \CH_{c-1}(X_{k(D_j)}).$$
By our assumption, there exists some dimension $c-1$ subset $W_{c-1}\subset X$ such that $$\varinjlim_{\emptyset\subset U\subset D_j} \CH_d(U\times W_{c-1})\simeq \CH_{c-1}((W_{c-1})_{k(D_j)})\twoheadrightarrow \CH_{c-1}(X_{k(D_j)}).$$
Let $[Z'_j]\in \varinjlim_{\emptyset\subset U\subset D_j} \CH_d(U\times W_{c-1})$ be a preimage to the image of $Z_j$ in $\CH_{c-1}(X_{k(D_j)})$ where $Z'_j$ is a cycle representative of $[Z'_j]$, and let $Z''_j$ be the closure of $Z'_j$ in $D_j\times X$. Then the image of $[Z_j]-[Z''_j]$ under $j^*$ is zero. By the localisation exact sequence
$$\varinjlim_{D_j'\subsetneq D_j} \CH_d(D_j'\times X)\xrightarrow{\iota_*}\CH_d(D_j\times X)\xrightarrow{j^*} \varinjlim_{\emptyset\subset U\subset D_j} \CH_d(U\times X)\to 0,$$
$[Z_j]-[Z''_j]$ comes from the image of $\CH_d(D_j'\times X)$ where $D'_j$ is a proper subset of $D_j$, hence of codimension at least $c$. Summing up gives our desired decomposition of $\Gamma'$.
\end{proof}
\begin{remark}
In \cite{Paranjape} and \cite{Laterveer}, Paranjape and Laterveer proved the equivalence between $X$ admitting a rational $c$-decomposition of the diagonal, and $\CH_i((W_i)_\Omega)\twoheadrightarrow \CH_i(X_\Omega)$ for $0\leq i\leq c-1$, where $\Omega$ is a universal domain containing $k$. Indeed, unlike the case of $c=1$, the surjection condition for $k(X)$ is not enough, and we have to run through all finitely generated field extensions $K/k$ here. If we only have a surjection by a single field extension $\Omega/k$, one can show that $\CH_i((W_i)_K)\to \CH_i(X_K)$ has torsion cokernel by a norm argument, thus we get a surjection in rational coefficients, but not necessarily a surjection in integral coefficients.
\end{remark}

\subsection{\textit{c}-decomposition of the diagonal with coefficients in \textit{R}}
More generally,
\begin{definition}
For a ring $R$, an algebraic $k$-scheme $X$ of pure dimension $d$ is said to admit a \emph{$c$-decomposition of the diagonal with coefficients in $R$} if
$$[\Delta_X]= \Gamma_0 + \Gamma_1 + \cdots + \Gamma_{c-1} + \Gamma'\in \CH^d(X\times_k X)_R\coloneqq \CH^d(X\times_k X)\otimes R,$$
where $\Gamma_i$ and $\Gamma'$ satisfy the same dimension restrictions as in definition \ref{def:c_decomp_of_diag}. These dimension restrictions will be assumed implicitly in the rest of this paper.
\end{definition}
In particular, if $R=\bbQ$, $X$ is said to admit a \emph{rational $c$-decomposition of the diagonal}. Equivalently, this means there exists some positive integer $m$ such that
$$m[\Delta_X]= \Gamma_0 + \Gamma_1 + \cdots + \Gamma_{c-1} + \Gamma'\in \CH^d(X\times_k X).$$
The case $R=\bbZ_\ell$ where $\ell$ is a prime is of our particular interest.
\begin{lemma}\label{prime to l decomposition}
Let $X$ be an algebraic $k$-scheme of pure dimension $d$. For a prime $\ell$, $X$ admits a $c$-decomposition of the diagonal with coefficients in $\bbZ_\ell$ if and only if there exists some positive integer $m$ coprime to $\ell$ such that
$$m[\Delta_X]= \Gamma_0 + \Gamma_1 + \cdots + \Gamma_{c-1} + \Gamma'\in \CH^d(X\times_k X).$$
\end{lemma}
\begin{proof}
The backward implication is clear because an integer $m$ coprime to $\ell$ is invertible in $\bbZ_\ell$. Now suppose $[\Delta_X]= \Gamma_0 + \Gamma_1 + \cdots + \Gamma_{c-1} + \Gamma'\in \CH^d(X\times_k X)_{\bbZ_\ell}.$ Let $A$ be the subgroup of $\CH^d(X\times_k X)$ generated by cycles supported on $\Supp(\Gamma_i)$ and $\Supp(\Gamma')$. Since $\bbZ_\ell$ is a flat module, there is an isomorphism $(\CH^d(X\times_k X)/A)\otimes \bbZ_\ell\simeq \CH^d(X\times_k X)_{\bbZ_\ell}/(A \otimes \bbZ_\ell)$, which means $[\Delta_X]=0\in (\CH^d(X\times_k X)/A)\otimes \bbZ_\ell$. Let $B$ be the subgroup of $\CH^d(X\times_k X)/A$ generated by $[\Delta_X]$. Since $B$ is abelian, by the fundamental theorem of finitely generated abelian groups, we have $B\simeq \bbZ^r\oplus \bigoplus_i \bbZ/p_i^{k_i}\bbZ$, which one can see that $[\Delta_X]=0\in B\otimes \bbZ_\ell$ if and only if $m[\Delta_X]=0\in B$ for some positive integer $m$ coprime to $\ell$.
\end{proof}
\begin{example}
When $c=1$, the smallest positive integer $m$ satisfying $m[\Delta_X]= \Gamma_0+\Gamma'\in \CH^d(X\times X)$ is the \emph{torsion order} $\Tor(X)$ of $X$ ($\Tor(X)=\infty$ if no such decomposition exists), see \cite{CL17}. Then $X$ admits a decomposition of the diagonal with coefficients in $\bbZ_\ell$ if $\Tor(X)<\infty$ is coprime to $\ell$. For example, for an Enriques surface $S$ over $\bbC$, \cite[Example 7.13]{Enriques} showed that $\CH_0(S_{\bbC(S)})_{\tors}$ is of order two, which implies that $\Tor(S)=2$. Therefore $S$ admits a decomposition of the diagonal with coefficients in $\bbZ_\ell$ for any odd prime $\ell$.
\end{example}
For $k=\bbC$, \cite[Theorem 3.18]{voisin} gave a sufficient condition for a smooth projective complex $n$-dimensional variety $X$ to admit a rational $c$-decomposition of the diagonal, namely, the rational cycle class maps $\cl_k\colon \CH_k(X)_\bbQ\to H^{2n-2k}_B(X, \bbQ)$ being injective for all $k<c$. While we cannot say much about other fields, such a property passes through finite field extensions:
\begin{proposition}\label{int to rat}
Let $X$ be an algebraic scheme over a field $k$ of pure dimension $d$.
\begin{enumerate}[label=(\alph*)]
\item If $X$ admits a $c$-decomposition of the diagonal (with coefficients in $R$) , then for any field extension $k'/k$, $X_{k'}$ admits a $c$-decomposition of the diagonal (with coefficients in $R$) too.
\item Suppose $\overline{X}\coloneqq X_{\overline{k}}$ admits a $c$-decomposition of the diagonal with coefficients in $\bbZ_\ell$ for some prime $\ell$, where $\overline{k}$ is the algebraic closure of $k$. Then $X$ admits a rational $c$-decomposition of the diagonal. Moreover, there exists a finite field extension $k_0/k$ where $k_0\subset \overline{k}$ such that $X_{k_0}$ admits a $c$-decomposition of the diagonal with coefficients in $\bbZ_\ell$. 
\end{enumerate}
\end{proposition}
\begin{proof}
\begin{enumerate}[label=(\alph*)]
\item We simply take the flat pullback along the base change $f\colon X_{k'} \to X$, which sends $\Delta_X$ to $\Delta_{X_{k'}}$ and preserves dimensions of projections of the cycles.
\item We show the second statement first. Note that $\CH^d(\overline{X}\times \overline{X})=\varinjlim \CH^d(X_{k'}\times X_{k'})$ where the direct limit runs through all fields $k'\subset \overline{k}$ such that $k'/k$ is a finite field extension. For a $c$-decomposition of $m[\Delta_{\overline{X}}]$, one can find a suitable finite field extension $k_0/k$ such that $m[\Delta_{\overline{X}}]$, each $\Gamma_i$, and $\Gamma'$ are all defined over $k_0$, so $m[\Delta_{X_{k_0}}]$ admits the same $c$-decomposition. For the first statement, we can now take the proper pushforward along the base change $f\colon X_{k_0} \to X$, which sends $\Delta_{X_{k_0}}$ to $\deg(f)\Delta_X$ and preserves dimensions of projections of the cycles. 
\end{enumerate}
\end{proof}
Before proceeding to the applications, let us discuss a class of examples admitting a $c$-decomposition of the diagonal.
\subsection{Cellular Pairs}\label{cellular}
If a scheme $X$ admits a $c$-decomposition of the diagonal for all $c$, we say that $X$ has a \emph{complete decomposition of the diagonal} in the sense of \cite[\S 4.3]{complete dec of diag}. An immediate example is $X=\bbP^d_k$, which has a complete decomposition of the diagonal because $\CH^d(\bbP^d_k\times_k \bbP^d_k)$ is generated by $[h^{d-i}\times h^i]$ for linear $i$-dimensional subspaces $h^i\subset \bbP^d_k$. More generally,
\begin{example}
Totaro in \cite[\S 3]{totaro} has defined the following. The class of \emph{linear schemes} $\textrm{Lin}_k$ over a field $k$ is defined inductively by
\begin{enumerate}[label=(\roman*)]
\item For any $n$, $\bbA^n_k\in \textrm{Lin}_k$.
\item If $X$ is a scheme over $k$ such that $X$ is a finite disjoint union of locally closed linear subschemes $X_i\in \textrm{Lin}_k$, then $X\in \textrm{Lin}_k$.
\item If $X\in \textrm{Lin}_k$ can be embedded into an affine space $\bbA^n_k$, then $\bbA^n_k \backslash X\in \textrm{Lin}_k$.
\end{enumerate}
Using higher Chow groups, Totaro has shown that any linear scheme $X$ satisfies the Chow-Künneth property: for any scheme $Y$ of finite type over $k$,
$$\CH^*(X) \otimes_\bbZ \CH^*(Y) \simeq \CH^*(X\times_k Y).$$
In particular, $X$ admits a complete decomposition of the diagonal. 
\end{example}
An important subclass of linear schemes is cellular schemes. An algebraic scheme $X$ is called a \emph{cellular scheme} if there exists a filtration
$$\emptyset =X_{-1} \hookrightarrow  X_0 \hookrightarrow \cdots \hookrightarrow X_N=X,$$
where for each $0\leq i\leq N$, $X_{i-1}\subset X_i$ is a closed subscheme and the complement is isomorphic to a finite disjoint union of affine spaces, i.e.
$$X_i\backslash X_{i-1}=U_{i1}\sqcup \cdots U_{im_i}, U_{ij}\simeq \bbA^{n_{ij}}$$
for some $m_i$ and $n_{ij}\geq 0$. Common examples include Grassmannian and flag varieties, cf. \cite[\S 19]{Fulton}. Let us generalise this situation.
\begin{definition}
Let $X$ be an algebraic scheme and $Z$ be a closed subscheme. The pair $(X,Z)$ is said to be a \emph{cellular pair} if there exists a filtration
$$Z=X_{-1} \hookrightarrow  X_0 \hookrightarrow \cdots \hookrightarrow X_N=X,$$
where for each $0\leq i\leq N$, $X_{i-1}\subset X_i$ is a closed subscheme and the complement is isomorphic to a finite disjoint union of affine spaces, i.e. $X_i\backslash X_{i-1}=U_{i1}\sqcup \cdots U_{im_i}, U_{ij}\simeq \bbA^{n_{ij}}$ for some $m_i$ and $n_{ij}\geq 0$.
\end{definition}
We see that $X$ is a cellular scheme if and only if (X,$\emptyset$) is a cellular pair.

\begin{example}
Any compact toric variety is a linear scheme; any \emph{smooth} compact toric variety is a cellular scheme, cf. \cite[\S 1]{totaro}.
\end{example}

\begin{proposition}\label{cellular c dec}
Let $X$ be an equi-dimensional algebraic scheme over a field, and $Z$ is a codimension $c$ subscheme. If $(X,Z)$ is a cellular pair, then $X$ admits a $c$-decomposition of the diagonal.
\end{proposition}
\begin{proof}
For each $-1\leq i \leq N$, let us define $\Delta_i \in Z_d(X_i \times X) $ iteratively as follows, where $d$ is the dimension of $X$. Let $\Delta_N\coloneqq \Delta_X\in Z_d (X \times X)$. Suppose we have defined $\Delta_i$. Consider the localisation exact sequence
$$\CH_d(X_{i-1} \times X) \xrightarrow{\iota_*} \CH_d(X_i \times X) \xrightarrow{j^*}  \CH_d(X_i \backslash X_{i-1} \times X) \to 0.$$
By homotopy invariance we have
$$\CH_d(X_i \backslash X_{i-1} \times X) \simeq \CH_d(\coprod_{j=1}^{m_i}\bbA^{n_{ij}} \times X) \simeq \bigoplus_{j=1}^{m_i} \CH_{d-n_{ij}}(X)$$ for some $m_i, n_{ij}$, so there exists some cycles $\gamma_{ij} \in Z_{d-n_{ij}}(X)$ such that $j^*([\Delta_i])\simeq \sum_{j=1}^{m_i}[\bbA^{n_{ij}} \times \gamma_{ij}]$. Write $[\gamma_{ij}]=\sum_s a_{ijs}[z_{ijs}]$ as a finite sum of prime cycles, and let
$$Z_{ij}\coloneqq \sum_s a_{ijs} \overline{\bbA^{n_{ij}} \times z_{ijs}} \in Z_d(X_i \times X)$$
be the sum of closures of $\bbA^{n_{ij}} \times z_{ijs}$. By construction we have $j^*(Z_{ij})=\bbA^{n_{ij}} \times \gamma_{ij} \in Z_d(\bbA^{n_{ij}} \times X)$. This gives $j^*([\Delta_i]-[\sum_{j=1}^{m_i} Z_{ij}])=0$, so by exactness of the localisation sequence we can pick some $\Delta_{i-1}\in Z_d(X_{i-1} \times X)$ such that $\iota_*([\Delta_{i-1}])\simeq [\Delta_i-\sum_{j=1}^{m_i} Z_{ij}]$.

We now observe that $[\Delta_{-1}]$ is supported in $Z\times X$, so its pushforward into $\CH_d(X\times X)$ admits the trivial $c$-decomposition. Iteratively, we see that if $\iota_*([\Delta_{i-1}])$ admits a $c$-decomposition, then $\iota_*([\Delta_i])$ also admits a $c$-decomposition because their difference is $[\sum_{j=1}^{m_i} Z_{ij}]$ which satisfies $\dim(\pr_1(\Supp(Z_{ij}))=n_{ij}$ and $\dim(\pr_2(\Supp(Z_{ij}))=d-n_{ij}$. Therefore $[\Delta_N]=[\Delta_X]$ admits a $c$-decomposition as desired.
\end{proof}
If we know the structure of $Z$, it is possible to push one step forward.
\begin{corollary}\label{cellular c+1 dec}
Let $X$ be a smooth projective variety over a field $k$, and $Z$ is a codimension $c$ smooth closed subvariety. If $(X,Z)$ is a cellular pair such that $Z$ admits a decomposition of the diagonal, then $X$ admits a $(c+1)$-decomposition of the diagonal.
\end{corollary}
\begin{proof}
With the notations of the proof in Proposition \ref{cellular c dec} above, we only have to worry about the decomposition of $\Delta_{-1}$. Write $[\Delta_Z]=[Z\times z]+\Gamma$ and consider the composition of correspondences
\begin{align*}
\circ\colon \Corr(Z, X) \times \Corr(Z, Z) &\to \Corr(Z, X) \\
(c', c) &\mapsto (\pr_{13})_*(\pr_{12}^*c \cdot \pr_{23}^*c').
\end{align*}
We have $\Delta_{-1}=\Delta_{-1} \circ [Z\times z]+\Delta_{-1}\circ \Gamma$. Now
$$\Supp(\Delta_{-1} \circ [Z\times z])\subset Z\times \pr_2(\Supp(\Delta_{-1})\cap (\Supp(z)\times X)).$$
Since $\Delta_{-1}$ and $[z\times X]$ are codimension $d-c$ cycles in $Z\times X$, by moving lemma, we can assume their intersection product has the expected codimension $2(d-c)$, i.e. dimension $c$. Together with $\pr_1(\Supp(\Delta_{-1}\circ \Gamma))$ being a proper subset of $Z$, we see that $\Delta_{-1}$ decomposes as a $(c+1)$-decomposition.
\end{proof}

\begin{example}\label{Witt index}
Let $\varphi$ be a smooth quadratic form on $V$ over a field $k$ with $\character(k)\neq 2$. Suppose the Witt index (cf. \cite{quadratic form}) of $\varphi$ is $c$. Then the smooth projective quadric $Q$ defined by the vanishing of $\varphi$ admits a $c$-decomposition of the diagonal. Indeed, let $d$ be the dimension of $Q$, so $Q\subset \bbP_k^{d+1}$ and $V$ is of dimension $d+2$. We have
$$(V,\varphi)=(V_{an}, \varphi_{an})\perp (V_1, \varphi_1)\perp \cdots \perp  (V_c, \varphi_c)$$
where $(V_{an}, \varphi_{an})$ is anisotropic and for each $1\leq i\leq c$, $(V_i,\varphi_i)$ is equivalent to the hyperbolic plane $\bbH$. First suppose $V_{an}\neq 0$. Consider the coordinates $x_i, y_i$ on $V_i$ such that $\varphi_i(x_i, y_i)=x_i^2-y_i^2=(x_i+y_i)(x_i-y_i)$, and make the change in coordinates $x'_i=x_i+y_i, y'_i=x_i-y_i$. Let $z_0, \ldots, z_{d+1-2c}$ be the coordinates on $V_{an}$. Then $Q$ is given by
$$Q\colon \varphi_{an}(z_0, \ldots, z_{d+1-2c})+\sum_{i=1}^c x_i'y_i' =0.$$
Now we make use of Proposition \ref{cellular c dec} by constructing some $Q_0$ making $(Q,Q_0)$ a cellular pair. Denote $Q_c\coloneqq Q$ and $Q_{c-i}\coloneqq Q_{c-i+1}\cap V(y_i')$. Then each $Q_{c-i}$ is a closed subscheme of $Q_{c-i+1}$, and the complement $Q_{c-i+1}\backslash Q_{c-i}$ is isomorphic to an affine space because there exists a unique $x_i'$ for each choice of $z_0, \ldots, z_{d+1-2c}$ and remaining choices of $x_j', y_j'$. So $(Q, Q_0)$ is a cellular pair, where $Q_0$ is simply defined by
$$Q_0\colon y_1'=\cdots =y_c'=\varphi_{an}(z_0, \ldots, z_{d+1-2c})=0,$$
so it is the projective cone consisting of lines joining $\bbP^{c-1}$ (given by the possible choices of $x_1', \ldots, x_c'$) and $\varphi_{an}(z_0, \ldots, z_{d+1-2c})=0$. This gives $\dim(Q_0)=(c-1)+(d-2c)+1=d-c$, i.e. $Q_0\subset Q$ is of codimension $c$, fulfilling the condition for a $c$-decomposition of the diagonal in Proposition \ref{cellular c dec}.

If $V_{an}=0$, then $2c=d+2$ and $Q_0\simeq \bbP^{c-1}$. Even if $Q_0$ is of codimension $c-1$ here, we see by corollary \ref{cellular c+1 dec} that $Q$ admits a $c$-decomposition of the diagonal. In fact, $Q$ is cellular in this case.
\end{example}

\subsection{Applications}
Considering the pullback action on refined unramified cohomology, we obtain the following vanishing result of refined unramified cohomology. This generalises the standard result for $c=1$, cf. \cite[Theorem 2.11]{Merkurjev}.
\begin{theorem}\label{main nr vanish}
Let $X$ be a smooth projective variety of dimension $d$ over a perfect field $k$. Let $m$ be the smallest positive integer such that $m[\Delta_X]$ admits a $c$-decomposition
$$m[\Delta_X]= \Gamma_0 + \Gamma_1 + \cdots + \Gamma_{c-1} + \Gamma'\in \CH^d(X\times_k X).$$
Then for any $A\in \{\bbZ/\ell^n, \bbZ_\ell, \bbQ_\ell, \bbQ_\ell/\bbZ_\ell\}$ where $\ell$ is a prime number invertible in $k$, and any integer $j$, $H^i_{c-1, \nr} (X, A(j))$ is $m$-torsion for all $i>2(c-1)+\cd(k)$.
\end{theorem}
Here $\cd(k)$ is the cohomological dimension of the field $k$. In particular, $\cd(k)=0$ if $k$ is algebraically closed, and $\cd(k)=1$ if $k$ is finite.
\begin{proof}
Consider the natural bi-additive pairing
$$\CH^d(X\times X) \times H^i_{c-1, \nr}(X, A(j)) \to H^i_{c-1, \nr}(X, A(j))$$
as in \cite[Corollary 6.8]{Moving} (See \S \ref{sec:chow_group}). Now the rational $c$-decomposition of the diagonal gives
$$m[\Delta_X]^*[\alpha]= \Gamma_0^*[\alpha] + \cdots + \Gamma_{c-1}^*[\alpha] + (\Gamma')^*[\alpha].$$
for any $[\alpha] \in H^i_{c-1, \nr}(X, A(j))$. We have $[\Delta_X]^*[\alpha]=[\alpha]$. Since $\pr_1(\Supp(\Gamma'))\subset X$ has codimension at least $c$, we have $(\Gamma')^*[\alpha]=0$, cf. \cite[Corollary 6.8(4)]{Moving}. So 
$$m[\alpha]= \Gamma_0^*[\alpha] + \cdots + \Gamma_{c-1}^*[\alpha].$$
It remains to show that $\Gamma_r^*[\alpha]=0$ for each $r$. Without loss of generality assume $\Gamma_r=[Z]$ is a prime cycle. Denote $W\coloneqq \pr_2(\Supp(\Gamma_r))$, which has dimension at most $r\leq c-1$. Let $\alpha\in H^i(U, A(j))$ for some open $U\subseteq X$ where $X\backslash U$ has codimension at least $c+1$. By the codimension $c$ purity theorem (see \cite[Corollary 1.6]{Moving}), we can assume $W\subset U$.

Let $\tau\colon \widetilde{W} \to W$ be a prime-to-$\ell$ alteration (see \S \ref{alteration}). Since $k$ is perfect, we can assume that $\widetilde{W}$ is defined over $k$ too. This means $\widetilde{W}$ is a smooth projective $k$-scheme with a proper surjective generically finite morphism $\tau$ where $\deg(\tau)$ is coprime to $\ell$. The generic points of $Z$ and $W$ satisfy $\eta_{Z}\in X\times \eta_{W}$, so $\id \times \tau \colon X\times \widetilde{W} \to X\times W$ is also proper, surjective, generically finite of degree $\deg(\tau)$. Now let $\widetilde{Z}\coloneqq \overline{(\id \times \tau)^{-1}\{\eta_{Z}\}}\subseteq X\times \widetilde{W}$, then it is related to $Z$ by
$$(\id \times \tau)_*[\widetilde{Z}]=\deg(\tau)[Z].$$
Now the cycle class of $Z\subset X\times U$ acts on $\alpha$ by $[Z]^*\alpha=(\pr_1)_*\exc(\cl_Z(Z)\cup \pr_2^*\alpha)$ (where $\exc$ is the excision map), cf. \cite[Lemma 4.1]{Moving} . By the projection formula we have
\begin{align*}
\deg(\tau)[Z]^*(\alpha) & \coloneqq (\pr_1)_*\exc(\cl_Z(\deg(\tau)[Z])\cup \pr_2^*\alpha)\\
& =(\pr_1)_*\exc(\cl_Z((\id \times \tau)_*[\widetilde{Z}])\cup \pr_2^*\alpha)\\
& = (\pr_1)_*(\id \times \tau)_*\left(\cl([\widetilde{Z}])\cup (\id \times \tau)^*\pr_2^*\alpha\right).
\end{align*}
The commutative diagram
\[\begin{tikzcd}
	{X\times \widetilde{W}} & {X\times U} \\
	{\widetilde{W}} & U
	\arrow[from=1-1, to=1-2]
	\arrow["{\pr_2}", from=1-1, to=2-1]
	\arrow["{\pr_2}", from=1-2, to=2-2]
	\arrow[from=2-1, to=2-2]
\end{tikzcd}\]
further tells us that $(\id \times \tau)^*\pr_2^*\alpha=\pr_2^*\tau^*\alpha$. Therefore, we see that $\deg(\tau)[Z]^*$ factors through $H^i(\widetilde{W}, A(j))$, which vanishes for $i>2(c-1)+\cd(k)$. So we have $\deg(\tau)[Z]^*\alpha=0$. Since $\deg(\tau)$ is coprime to $\ell$, they are invertible in $\bbZ_\ell$, which means $[Z]^*\alpha=0$ as desired.
\end{proof}
\begin{remark}
Let $k=\bbC$ and $A$ be any abelian group. Then if we denote $H^i_{BM}(X, A(n))=H^{BM}_{2d-i}(X_{an}, A(d-n))$ where $A(n)=A\otimes_\bbZ (2\pi i)^n\bbZ$, one can define $H^i_{j, \nr} (X, A(n))$ analogously, cf. \cite[\S 10]{Refined}. In this sense, Theorem \ref{main nr vanish} also holds analogously, i.e. if $X$ is a smooth projective complex variety admitting a $c$-decomposition of the diagonal, then $H^i_{c-1, \nr} (X, A(j))$ vanishes for all $i>2(c-1)$.
\end{remark}
Another classical application of decomposition of the diagonal is that $H^3(X, \bbZ_\ell(2))$ is torsion-free. We can also generalise the statement.
\begin{proposition}\label{torsion free}
Let $X$ be a smooth projective variety over an algebraically closed field $k=\overline{k}$, and $\ell$ a prime invertible in $k$. Suppose $X$ admits a $c$-decomposition of the diagonal with coefficients in $\bbZ_\ell$. Then for any integer $j$,
\begin{enumerate}[label=(\alph*)]
\item $H^{2c+1}(X, \bbZ_\ell(j))$ is torsion-free.
\item $H^{2c-1}(X, \bbZ_\ell(j))=0$.
\end{enumerate}
\end{proposition}
\begin{proof}
For the first part, let $m[\Delta_X]= \Gamma_0 + \Gamma_1 + \cdots + \Gamma_{c-1} + \Gamma'$ be the $c$-decomposition of the diagonal with coefficients in $\bbZ_\ell$, where $m$ is a positive integer coprime to $\ell$. For any $\alpha\in H^{2c+1}(X, \bbZ_\ell(j))$, the pullback action gives
$$m\alpha=m[\Delta_X]^*\alpha=\Gamma_0^*\alpha + \cdots + \Gamma_{c-1}^*\alpha + (\Gamma')^*\alpha=(\Gamma')^*\alpha$$
where we see that $\Gamma_r^*\alpha=0$ for each $0\leq r\leq c-1$ using the same proof as in Theorem \ref{main nr vanish} above (by taking $U=X$). Now we write $\Gamma'=\sum_{i\in I}a_i[Z_i]$ as a finite sum of irreducible $Z_i\subset X \times X$. Write $D_i\coloneqq \pr_1(Z_i)$, then $D_i\subset X$ is of codimension at least $c$. Consider prime-to-$\ell$ alteration $\tau_i\colon \widetilde{D_i}\to D_i$ (this time over the same algebraically closed field $k$). Just as in the proof of Theorem \ref{main nr vanish}, we can construct $\widetilde{Z_i}\coloneqq \overline{((\tau_i)\times \id)^{-1}\{\eta_{Z_i}\}}\subseteq \widetilde{D_i}\times X$ and obtain
$$(\tau_i\times \id)_*[\widetilde{Z_i}]=\deg(\tau_i)[Z_i]$$
where $\deg(\tau_i)$ is invertible in $\bbZ_\ell$. Let $c_i=\dim X -\dim \widetilde{D_i} = \codim_X(D_i)\geq c$, then we see that $[Z_i]^*$ factorises as
$$[Z_i]^*\colon H^{2c+1}(X, \bbZ_\ell(j)) \xrightarrow{\frac{1}{\deg(\tau_i)}[\widetilde{Z_i}]^*} H^{2c+1-2c_i}(\widetilde{D_i}, \bbZ_\ell(j-c_i))\xrightarrow{(\tau_i)_*}H^{2c+1}(X, \bbZ_\ell(j)).$$
If $c_i\geq c+1$, then $H^{2c+1-2c_i}(\widetilde{D_i}, \bbZ_\ell(j-c_i))$ vanishes. Let $I'\coloneqq \{i\in I\mid c_i=c\}$, then we obtain the factorisation
$$m\cdot \id=(\Gamma')^*\colon H^{2c+1}(X, \bbZ_\ell(j)) \to \bigoplus_{i\in I'} H^1(\widetilde{D_i}, \bbZ_\ell(j-c))\to H^{2c+1}(X, \bbZ_\ell(j)).$$
Since $m$ is invertible in $\bbZ_\ell$, we can further divide by $m$ and obtain
$$\id=\dfrac{1}{m}(\Gamma')^*\colon H^{2c+1}(X, \bbZ_\ell(j)) \to \bigoplus_{i\in I'} H^1(\widetilde{D_i}, \bbZ_\ell(j-c))\to H^{2c+1}(X, \bbZ_\ell(j)).$$
Now we are ready to prove that $H^{2c+1}(X, \bbZ_\ell(j))$ is torsion-free. By the factorisation above, it suffices to see that each $H^1(\widetilde{D_i}, \bbZ_\ell(j-c))$ is torsion free. Indeed, for each $\ell^r$, the long exact Bockstein sequence gives
$$0\to \bbZ_\ell(j-c)\xrightarrow{\times \ell^r}\bbZ_\ell(j-c)\twoheadrightarrow  \mu_{\ell^r}^{\otimes (j-c)}\xrightarrow{0} H^1(\widetilde{D_i}, \bbZ_\ell(j-c))\xrightarrow{\times \ell^r}H^1(\widetilde{D_i}, \bbZ_\ell(j-c)),$$
so $H^1(\widetilde{D_i}, \bbZ_\ell(j-c))[\ell^r]=0$. Therefore $H^1(\widetilde{D_i}, \bbZ_\ell(j-c))_{\tors}=H^1(\widetilde{D_i}, \bbZ_\ell(j-c))[\ell^\infty]=0$.

For the second part, the above proof applies verbatim to show that each $[Z_i]^*$ factorises as
$$[Z_i]^*\colon H^{2c-1}(X, \bbZ_\ell(j)) \xrightarrow{\frac{1}{\deg(\tau_i)}[\widetilde{Z_i}]^*} H^{2c-1-2c_i}(\widetilde{D_i}, \bbZ_\ell(j-c_i))\xrightarrow{(\tau_i)_*}H^{2c-1}(X, \bbZ_\ell(j)).$$
Since $c_i\geq c$, $H^{2c-1-2c_i}(\widetilde{D_i}, \bbZ_\ell(j-c_i))$ vanishes, and hence summing up shows that $\id=\dfrac{1}{m}(\Gamma')^*$ factorises through $0$, as desired.
\end{proof}
In particular, this verifies the fact that the odd cohomology groups vanish if $X$ is cellular.
\begin{remark}\label{coniveau}
\begin{enumerate}[label=(\alph*)]
\item More generally, the same proof above shows the following: let $X$ be a smooth projective variety over perfect field $k$. Suppose $X$ admits a $c$-decomposition of the diagonal with coefficients in $\bbZ_\ell$, where $\ell$ is a prime invertible in $k$. Then for any $A\in \{\bbZ/\ell^r, \bbZ_\ell, \bbQ_\ell, \bbQ_\ell/\bbZ_\ell\}$ and any integer $j$,
$$\widetilde{N}^cH^i(X, A(j))=N^cH^i(X, A(j))=H^i(X, A(j))$$
for all $i>2(c-1)+\cd(k)$. Here $N^c$ and $\widetilde{N}^c$ denote the coniveau and the strong coniveau filtrations respectively.
\item For $c\geq 2$, by \cite[Theorem 1.1]{Fumiaki}, there exists a smooth projective rational variety $X$ over algebraically closed field $k$ such that the inclusion $\widetilde{N}^cH^{2c+1}(X, \bbZ_\ell)\subset N^cH^{2c+1}(X, \bbZ_\ell)$ is strict. This means that $X$ does not admit a $c$-decomposition of the diagonal even if it is rational.
\item \sloppy Again, Proposition \ref{torsion free} holds over $\bbC$ analogously: suppose $X$ is a smooth projective complex variety admitting a $c$-decomposition of the diagonal. Then $H^{2c-1}(X_{an}, \bbZ(j))=0$ and $H^{2c+1}(X_{an}, \bbZ(j))$ is torsion-free.
\item In general, part (a) of Proposition \ref{torsion free}, i.e. the torsion-freeness of $H^{2c+1}(X, \bbZ_\ell(j))$, holds for any perfect field $k$ containing all $\ell$-power roots of unity which are of cohomological dimension at most $2$. The former condition can be replaced by some other conditions that ensure the surjectivity of $$H^0(\widetilde{D_i}, \bbZ_\ell(j-c))\to H^0(\widetilde{D_i}, \mu_{\ell^r}^{\otimes (j-c)})$$
in the Bockstein sequence, e.g. if $j=c$.
\end{enumerate}
\end{remark}

\section{Galois Action on Finite Field}\label{Galois}
We first recollect some facts about Galois actions. Consider a finite field $\bbF_q$ of characteristic $p$ and with $q=p^r$ elements. Its algebraic closure $\overline{\bbF_q}=\varinjlim \bbF_{q^n}$ coincides with its separable closure. Let $G$ be the absolute Galois group $G\coloneqq \Gal(\overline{\bbF_q}/\bbF_q) \simeq \varprojlim \bbZ/n\bbZ = \widehat\bbZ$,
where the geometric Frobenius morphism (i.e. the inverse of $x\mapsto x^q$) generates each finite quotient of $G$.

From this section onwards, for an algebraic scheme $X$ over a finite field $k$, denote $\overline{X}\coloneqq X\times_{\Spec(k)}\Spec(\overline{k})$ its base change to algebraic closure $\overline{k}$. Then we note that for $A\in \{\bbZ/\ell^r, \bbZ_\ell, \bbQ_\ell, \bbQ_\ell/\bbZ_\ell\}$, $\CH^i(\overline{X})$, $H^i(\overline{X}, A(n))$, $H^i_{BM}(\overline{X}, A(n))$, $H^i(F_j\overline{X}, A(n))$ and $H^i_{j, \nr}(\overline{X}, A(n))$ have the natural continuous $G$-module structures, cf. \cite[\S 3]{BS26}.
\begin{proposition}\label{HS SES + H^1(G)=_G}
Let $X$ be an algebraic scheme over a finite field $k$ with absolute Galois group $G= \Gal(\overline{k}/k)$, and $\ell$ a prime invertible in $k$. For $A\in \{\bbZ/\ell^r, \bbZ_\ell, \bbQ_\ell, \bbQ_\ell/\bbZ_\ell\}$ and $i\geq 1$, there is a short exact sequence
\begin{align}\label{HS SES}
0\to H^{i-1}(\overline{X}, A(n))_G\to H^i(X, A(n)) \xrightarrow{f^*} H^i(\overline{X}, A(n))^G \to 0
\end{align}
where $f^*$ is induced by the base change $f\colon \overline{X}\to X$.
\end{proposition}
\begin{proof}
\sloppy We first show the short exact sequence holds with $H^{i-1}(\overline{X}, A(n))_G$ replaced by $H^1_{\cont}(G, H^{i-1}(\overline{X}, A(n)))$. For $A=\bbZ/\ell^r$, consider the Hochschild-Serre spectral sequence
$$H^i_{\cont}(G, H^j(\overline{X}, \mu_{\ell^r}^{\otimes n}))\Rightarrow H^{i+j}(X, \mu_{\ell^r}^{\otimes n}).$$
As $k\simeq \bbF_q$ has cohomological dimension 1, the sequence collapses on the second page, giving
$$0\to H^1_{\cont}(G, H^{i-1}(\overline{X}, \mu_{\ell^r}^{\otimes n}))\to H^i(X, \mu_{\ell^r}^{\otimes n}) \xrightarrow{f^*} H^i(\overline{X}, \mu_{\ell^r}^{\otimes n})^G \to 0.$$
For $A=\bbZ_\ell$, by identifying $H^{i-1}(\overline{X}, \bbZ_\ell(n))$ with Jannsen's continuous cohomology (as in \S \ref{sec:etale_coh}), we obtain the analogous Hochschild-Serre spectral sequence (and hence the short exact sequence), cf. \cite[Remark 3.5]{Jannsen}. 
Since taking $\otimes \bbQ_\ell$ and taking direct limit are both exact functors, the sequence is also exact for $A\in \{\bbQ_\ell, \bbQ_\ell/\bbZ_\ell\}$.

Now let $M_r=H^{i-1}(\overline{X}, \mu_{\ell^r}^{\otimes n})$, which is a discrete torsion $G$-module. If we denote by $F\in G$ the geometric Frobenius morphism, then we have a natural map
\begin{align*}
Z^1_{\cont}(G, M_r) &\xrightarrow{\sim} M_r \\
(f\colon G \to M_r) &\mapsto f(F)
\end{align*}
which is an isomorphism: the injectivity follows from the fact that $G$ is topologically generated by $F$, so every $f$ is uniquely determined by $f(F)$. On the other hand, given the value of $f(F)$, one can extend $f$ to whole $G$ naturally, and since $M_r$ is torsion, $f$ will factor through $G/nG\simeq \bbZ/n\bbZ$ for some $n$, which implies $f$ is continuous. We obtain
$$H^1_{\cont}(G, M_r)\simeq \coker(M_r \xrightarrow{\id-F}M_r) = (M_r)_G.$$
This proves the case where $A=\bbZ/\ell^r$. For $A=\bbZ_\ell$, since each $M_r$ is finite (by Deligne's finiteness theorem in \cite{SGA}), the Mittag-Leffler condition is satisfied, implying
$$H^1_{\cont}(G, H^{i-1}(\overline{X}, \bbZ_\ell(n)))= \varprojlim_r H^1_{\cont}(G, M_r)=\varprojlim_r (M_r)_G =H^{i-1}(\overline{X}, \bbZ_\ell(n))_G .$$
The same isomorphism holds for $A\in \{\bbQ_\ell, \bbQ_\ell/\bbZ_\ell\}$ by tensoring with $\bbQ_\ell$ and taking direct limit respectively.
\end{proof}

Another useful tool is Deligne's theory of weights. Let $\Rep(G, \bbQ_\ell)$ be the category of finite-dimensional $\bbQ_\ell$-vector spaces with continuous $G$-action. $V\in \Rep(G, \bbQ_\ell)$ is said to have pure weights $m$ if all eigenvalues of the geometric Frobenius action on $V$ has (via any embedding $\overline{\bbQ_\ell}\to \bbC$) absolute value $q^{m/2}$. We have the following well-known application.

\begin{proposition}\label{weight}
Let $X$ be a smooth projective variety over a finite field $k$ with absolute Galois group $G= \Gal(\overline{k}/k)$, and $\ell$ a prime invertible in $k$. If $i-2j\neq 0$, then
$$H^i(\overline{X}, \bbQ_\ell(j))^G=H^i(\overline{X}, \bbQ_\ell(j))_G=0.$$
Consequently, $H^i(\overline{X}, \bbZ_\ell(j))^G$ and $H^i(\overline{X}, \bbZ_\ell(j))_G$ are torsion groups.
\end{proposition}
\begin{proof}
Note that $H^i(\overline{X}, \bbQ_\ell(j))^G$ and $H^i(\overline{X}, \bbQ_\ell(j))_G$ are the kernel and cokernel of the map
$$H^i(\overline{X}, \bbQ_\ell(j))\xrightarrow{\id - F}H^i(\overline{X}, \bbQ_\ell(j))$$
since $G$ is topologically generated by the geometric Frobenius $F$. Now Deligne's proof of the Weil Conjectures shows that $H^i(\overline{X}, \bbQ_\ell(j))$ has pure weights $i-2j\neq 0$, so $1$ is not an eigenvalue of the geometric Frobenius action. Therefore $\id - F$ is an injective endomorphism of a finite dimensional vector space, which means it is an isomorphism.
\end{proof}

\subsection{Applications of a \textit{c}-decomposition of the diagonal}
In Proposition \ref{torsion free} we saw that if a smooth projective $\overline{k}$-variety $\overline{X}$ admits a $c$-decomposition of the diagonal with coefficients in $\bbZ_\ell$, then for prime $\ell$ invertible in $k$ and integer $j$, $H^{2c+1}(\overline{X}, \bbZ_\ell(j))$ is torsion-free. This property alone gives us an interesting consequence.

\begin{lemma}\label{base change 2}
Let $X$ be a smooth projective variety over a finite field $k$ with absolute Galois group $G$, and $\ell$ a prime invertible in $k$. Let $k'$ be a finite field extension of $k$ where $k'\subset \overline{k}$ with absolute Galois group $G'\coloneqq \Gal(\overline{k}/k')$, and $X'\coloneqq X_{k'}$. Suppose $H^i(\overline{X}, \bbZ_\ell(j))$ is torsion-free for some $i,j$ such that $i-2j\neq 0$. The group cohomology restriction map
\begin{align*}
\res\colon H^1_{\cont}(G, H^i(\overline{X}, \bbZ_\ell(j))) &\xrightarrow{\sim} H^1_{\cont}(G', H^i(\overline{X}, \bbZ_\ell(j)))^{G/G'}
\end{align*}
is an isomorphism.
\end{lemma}
\begin{proof}
Recall that for any continuous $G$-module $M$, since $G'$ is a closed normal subgroup of $G$, there is a Hochschild-Serre spectral sequence
$$H^p_{\cont}(G/G', H^q_{\cont}(G', M))\Rightarrow H^{p+q}_{\cont}(G, M)$$
giving the inflation-restriction exact sequence 
$$0\to H^1_{\cont}(G/G', M^{G'})\to H^1_{\cont}(G, M) \xrightarrow{\res} H^1_{\cont}(G', M)^{G/G'}\to H^2_{\cont}(G/G', M^{G'}).$$
In our situation, $M=H^i(\overline{X}, \bbZ_\ell(j))$. However, $H^i(\overline{X}, \bbZ_\ell(j))^{G'}$ is in fact trivial: by Proposition \ref{weight}, since $i-2j\neq 0$, $H^i(\overline{X}, \bbZ_\ell(j))^{G'}$ is torsion. But $H^i(\overline{X}, \bbZ_\ell(j))^{G'}$, as a subgroup of $H^i(\overline{X}, \bbZ_\ell(j))$, is torsion-free. This means $H^i(\overline{X}, \bbZ_\ell(j))^{G'}$ can only be trivial. Therefore
$$H^1_{\cont}(G/G', H^i(\overline{X}, \bbZ_\ell(j))^{G'})=H^2_{\cont}(G/G', H^i(\overline{X}, \bbZ_\ell(j))^{G'})=0,$$
implying the desired isomorphism.
\end{proof}
Combining with Proposition \ref{torsion free}, we have
\begin{corollary}\label{base change 3}
Let $X$ be a smooth projective variety over a finite field $k$ with absolute Galois group $G$, and $\ell$ be a prime invertible in $k$. Suppose $\overline{X}$ admits a $c$-decomposition of the diagonal with coefficients in $\bbZ_\ell$. Then for any finite field extension $k'/k$ with absolute Galois group $G'$,
$$H^{2c+1}(\overline{X}, \bbZ_\ell (c+1))_G\simeq H^{2c+1}(\overline{X}, \bbZ_\ell(c+1))^{G/G'}_{G'}.$$
\end{corollary}
We can further utilise the $c$-decomposition of the diagonal by refining the construction in the proof of Proposition \ref{torsion free}, giving the following key propositions of our paper.
\begin{proposition}\label{lifting to algebraic class}
Let $X$ be a smooth projective variety over a finite field $k$ with absolute Galois group $G$, and $\ell$ is a prime invertible in $k$. Suppose $\overline{X}$ admits a $c$-decomposition of the diagonal with coefficients in $\bbZ_\ell$. Then the image of
$$H^{2c+1}(\overline{X}, \bbZ_\ell(c+1))_G \hookrightarrow H^{2c+2}(X, \bbZ_\ell(c+1)),$$
is algebraic, where the map is obtained by the short exact sequence (\ref{HS SES}).
\end{proposition}
\begin{proof}
Let $m[\Delta_{\overline{X}}]= \Gamma_0 + \Gamma_1 + \cdots + \Gamma_{c-1} + \Gamma'$ be a  $c$-decomposition of the diagonal with coefficients in $\bbZ_\ell$, where $m$ is a positive integer coprime to $\ell$. As in the proof of Proposition \ref{torsion free}, we see that 
$m\alpha=(\Gamma')^*\alpha $ for $\alpha\in H^{2c+1}(\overline{X}, \bbZ_\ell(c+1))$. Write $\Gamma'=\sum_{i\in I}a_i[Z_i]$ as a finite sum of irreducible $Z_i\subset \overline{X} \times \overline{X}$ and let $D'_i\coloneqq \pr_1(Z_i)$, then $D'_i\subset \overline{X}$ is of codimension at least $c$. Let $\tau'_i\colon \widetilde{D'_i}\to D'_i$ be a prime-to-$\ell$ alteration (over the same algebraically closed field $\overline{k}$), then
$$(\tau'_i\times \id)_*[\widetilde{Z_i}]=\deg(\tau'_i)[Z_i]$$
where $\widetilde{Z_i}\coloneqq \overline{(\tau'_i\times \id)^{-1}\{\eta_{Z_i}\}}\subseteq \widetilde{D'_i}\times \overline{X}$ and $\deg(\tau'_i)$ is invertible in $\bbZ_\ell$.

Now $\widetilde{D'_i}$ and $D'_i$ are varieties over the algebraic closure of finite field $k$, so they are defined over some subfield $k'\subset \overline{k}$ where $k'/k$ is a finite field extension. So we can push them forward as $k$-varieties, i.e. consider the disjoint union of the Galois orbits
$$\widetilde{D_i}\coloneqq \coprod_{\sigma\in \Gal(k'/k)}\sigma \widetilde{D'_i}\textrm{  and }D_i\coloneqq \coprod_{\sigma\in \Gal(k'/k)}\sigma D'_i.$$
Notice that they are $G$-invariant, so they are defined over $k$. We may also define $\tau_i\coloneqq \coprod_{\sigma\in \Gal(k'/k)}\sigma \tau'_i$, so that we have a commutative diagram
\[\begin{tikzcd}
	{\widetilde{D'_i}} & {D'_i} \\
	{\widetilde{D_i}} & {D_i}
	\arrow["{\tau'_i}", from=1-1, to=1-2]
	\arrow["{\widetilde{p}}", from=1-1, to=2-1]
	\arrow["p", from=1-2, to=2-2]
	\arrow["{\tau_i}", from=2-1, to=2-2]
\end{tikzcd}\]
We now have $\widetilde{Z_i}\subset \overline{\widetilde{D_i}}\times \overline{X}$ where $c_i\coloneqq \dim\overline{X}-\dim \overline{\widetilde{D_i}}= \codim(\overline{D_i}) \geq c$. Then we can again proceed as in the proof of Proposition \ref{torsion free} and obtain a factorisation
$$\id=\dfrac1m(\Gamma')^*\colon H^{2c+1}(\overline{X}, \bbZ_\ell(c+1)) \to \bigoplus_{i\in I'} H^1(\overline{\widetilde{D_i}}, \bbZ_\ell(1))\xrightarrow{\overline{\tau}_*} H^{2c+1}(\overline{X}, \bbZ_\ell(c+1))$$
where $I'=\{i\in I\mid c_i=c\}$ and $\tau_*\coloneqq \sum_{i\in I'}a_i(\tau_i)_*$. In particular, $\overline{\tau}$ is a $G$-equivariant surjective proper pushforward. Since the group coinvariant functor is right exact, the surjectivity of $\overline{\tau}_*$ is preserved after taking group coinvariants. Consider the commutative diagram 
\[\begin{tikzcd}
	{\bigoplus_{i\in I'} H^1(\overline{\widetilde{D_i}}, \bbZ_\ell(1))_G} & {\bigoplus_{i\in I'} H^2(\widetilde{D_i}, \bbZ_\ell(1))} & {\bigoplus_{i\in I'} CH^1(\widetilde{D_i})_{\bbZ_\ell}} \\
	{H^{2c+1}(\overline{X}, \bbZ_\ell(c+1))_G} & {H^{2c+2}(X, \bbZ_\ell(c+1))} & {CH^{c+1}(X)_{\bbZ_\ell}}
	\arrow[hook, from=1-1, to=1-2]
	\arrow["{\overline{\tau}_*}", two heads, from=1-1, to=2-1]
	\arrow["{\tau_*}", from=1-2, to=2-2]
	\arrow["{\bigoplus_{i\in I'} \cl_{\widetilde{D_i}}^1}"', from=1-3, to=1-2]
	\arrow["{\tau_*}", from=1-3, to=2-3]
	\arrow[hook, from=2-1, to=2-2]
	\arrow["{\cl_X^{c+1}}"', from=2-3, to=2-2]
\end{tikzcd}\]
where the injections come from the exact sequence (\ref{HS SES}), and each vertical arrow is the proper pushforward constructed analogously as above. Now Proposition \ref{weight} tells us that $H^1(\overline{\widetilde{D_i}}, \bbZ_\ell(1))_G$, and hence its image in $H^2(\widetilde{D_i}, \bbZ_\ell(1))$, is torsion. It remains to see that every torsion class in $H^2(\widetilde{D_i}, \bbZ_\ell(1))$ is algebraic (for instance, it is an immediate corollary of results in \cite{bloch}, since the image of $\CH^1(\widetilde{D_i})[\ell^\infty]\xrightarrow[\sim]{\lambda^1}H^1(\widetilde{D_i}, \bbQ_\ell/\bbZ_\ell(1))\xrightarrow{-\delta} H^2(\widetilde{D_i}, \bbZ_\ell(1))$ contains all torsion classes), and we are done by diagram chasing.
\end{proof}
\begin{proposition}\label{filtration vanish}
Let $X$ be a smooth projective variety over a finite field $k$, and $\ell$ be a prime invertible in $k$. Suppose $\overline{X}$ admits a $c$-decomposition of the diagonal with coefficients in $\bbZ_\ell$. Then the natural restriction map
$$H^{2c+1}(X, \bbZ_\ell(c+1))\to H^{2c+1}(F_{c-1}X, \bbZ_\ell(c+1))$$
is the zero map.
\end{proposition}
\begin{proof}
By \cite[Lemma 5.7 and corollary 5.10]{Refined}, there is an exact sequence
$$\varinjlim_{Z\subset X, \codim(Z)=c}H^{2c+1}_Z(X, \bbZ_\ell(c+1)) \xrightarrow{\iota_*} H^{2c+1}(X, \bbZ_\ell(c+1))\to H^{2c+1}(F_{c-1}X, \bbZ_\ell(c+1))$$
where the direct limit runs through all closed reduced subschemes $Z\subset X$ of codimension $c$. Therefore what we have to prove is the surjectivity of $\iota_*$.

In the proof of Proposition \ref{lifting to algebraic class} above, we saw that there is a factorisation
$$\id\colon H^{2c+1}(\overline{X}, \bbZ_\ell(c+1)) \to \bigoplus_{i\in I'} H^1(\overline{\widetilde{D_i}}, \bbZ_\ell(1))\xrightarrow{\overline{\tau}_*} H^{2c+1}(\overline{X}, \bbZ_\ell(c+1))$$
for a finite collection of smooth varieties $\widetilde{D_i}$ of dimension $\dim(X)-c$, where we saw that the $G$-equivariant pushforward $\overline{\tau}_*$ is surjective. The same construction also gives a factorisation
$$\id\colon H^{2c}(\overline{X}, \bbZ_\ell(c+1)) \to \bigoplus_{i\in I'} H^0(\overline{\widetilde{D_i}}, \bbZ_\ell(1))\xrightarrow{\overline{\tau}_*} H^{2c}(\overline{X}, \bbZ_\ell(c+1))$$
where the $G$-equivariant pushforward $\overline{\tau}_*$ is surjective. Consider the commutative diagram

\[\begin{tikzcd}
	0 & 0 \\
	{\bigoplus_{i\in I'} H^0(\overline{\widetilde{D_i}}, \bbZ_\ell(1))_G} & {H^{2c}(\overline{X}, \bbZ_\ell(c+1))_G} \\
	{\bigoplus_{i\in I'} H^1(\widetilde{D_i}, \bbZ_\ell(1))} & {H^{2c+1}(X, \bbZ_\ell(c+1))} \\
	{\bigoplus_{i\in I'} H^1(\overline{\widetilde{D_i}}, \bbZ_\ell(1))^G} & {H^{2c+1}(\overline{X}, \bbZ_\ell(c+1))^G} \\
	0 & 0
	\arrow[from=1-1, to=2-1]
	\arrow[from=1-2, to=2-2]
	\arrow["{\overline{\tau}_*}", from=2-1, to=2-2]
	\arrow[from=2-1, to=3-1]
	\arrow[from=2-2, to=3-2]
	\arrow["{\tau_*}", from=3-1, to=3-2]
	\arrow[from=3-1, to=4-1]
	\arrow[from=3-2, to=4-2]
	\arrow["{\overline{\tau}_*}", from=4-1, to=4-2]
	\arrow[from=4-1, to=5-1]
	\arrow[from=4-2, to=5-2]
\end{tikzcd}\]
where each column is the short exact sequence (\ref{HS SES}). Since the group coinvariant functor is right exact, we see that $\overline{\tau}_*\colon \bigoplus_{i\in I'} H^0(\overline{\widetilde{D_i}}, \bbZ_\ell(1))_G \twoheadrightarrow H^{2c}(\overline{X}, \bbZ_\ell(c+1))_G$ is surjective. On the other hand, $H^{2c+1}(\overline{X}, \bbZ_\ell(c+1))^G$ is in fact zero, since it is torsion for weight reasons (Proposition \ref{weight}), but it is also torsion-free as a submodule of $H^{2c+1}(\overline{X}, \bbZ_\ell(c+1))$ (Proposition \ref{torsion free}). Therefore, by diagram chasing we see that
$$\tau_*\colon \bigoplus_{i\in I'} H^1(\widetilde{D_i}, \bbZ_\ell(1)) \twoheadrightarrow H^{2c+1}(X, \bbZ_\ell(c+1))$$
is also surjective. We are done because the proper pushforward along $\widetilde{D_i} \rightarrow X$ factorises through $\bigoplus_{i\in I'} H^{2c+1}_{D_i}(X, \bbZ_\ell(c+1))$.
\end{proof}

\section{Cycle Class Map}\label{cycle class map}
Let us combine the above with some results in \cite[\S 7]{Refined} on the cycle class map.
\begin{proposition}\label{class map cokernel}
Let $X$ be a smooth projective variety over a perfect field $k$ where $\cd(k)\leq 2$, and let $\ell$ be a prime invertible in $k$. If $X$ admits a rational $c$-decomposition of the diagonal, then there is a natural isomorphism
$$\coker (\cl^{c+1}_X\colon \CH^{c+1}(X)_{\bbZ_\ell}\to H^{2c+2}(X, \bbZ_\ell(c+1)))[\ell^{\infty}]\simeq H^{2c+1}_{c-1,\nr}(X, \bbQ_\ell / \bbZ_\ell(c+1)).$$
In particular, if $X$ admits a $c$-decomposition of the diagonal with coefficients in $\bbZ_\ell$, then $\coker (\cl^{c+1}_X)[\ell^{\infty}]=0$.
\end{proposition}
\begin{proof}
By \cite[Theorem 7.7]{Refined}, we have
$$\coker (\cl^i_X)[\ell^{\infty}]\simeq \frac{H^{2i-1}_{i-2,\nr}(X, \bbQ_\ell / \bbZ_\ell(i))}{H^{2i-1}_{i-2,\nr}(X, \bbQ_\ell(i))}.$$
\sloppy If $X$ admits a rational $c$-decomposition of the diagonal, by Theorem \ref{main nr vanish}, $H^{2i-1}_{i-2,\nr}(X, \bbQ_\ell(i))=0$. If the rational decomposition is in fact prime-to-$\ell$, then Theorem \ref{main nr vanish} gives $H^{2i-1}_{i-2,\nr}(X, \bbQ_\ell / \bbZ_\ell(i))=0$ too.
\end{proof}
\begin{proposition}\label{class map kernel}
Let $X$ be a smooth projective variety over a field $k$ where $\cd(k)\leq 2$, and $\ell$ be a prime invertible in $k$.
\begin{enumerate}[label=(\alph*)]
\item Suppose $k$ is the perfect closure of a finitely generated field. If $X$ admits a $c$-decomposition of the diagonal with coefficients in $\bbZ_\ell$, then $\cl^{c+1}_X\colon \CH^{c+1}(X)_{\bbZ_\ell}\to H^{2c+2}(X, \bbZ_\ell(c+1))$ is injective.
\item Suppose $k$ is algebraically closed. If $X$ admits a $c$-decomposition of the diagonal with coefficients in $\bbZ_\ell$, then $\ker (\cl^{c+1}_X) \simeq \CH^{c+1}(X)_{\alg}\otimes \bbZ_\ell$ consists of algebraically trivial cycles.
\end{enumerate}
\end{proposition}
\begin{proof}
By \cite[Proposition 7.11]{Refined}, we have
$$\ker (\widetilde{\cl}^i_X\colon A^i(X)_{\bbZ_\ell}\to H^{2i}(X, \bbZ_\ell(i)))=\frac{H^{2i-1}_{i-2,\nr}(X, \bbZ_\ell(i))}{H^{2i-1}(X, \bbZ_\ell(i))}$$
where $A^i(X)_{\bbZ_\ell}\coloneqq \CH^i(X)_{\bbZ_\ell}/N^{i-1}\CH^i(X)_{\bbZ_\ell}$.
\begin{enumerate}[label=(\alph*)]
\item If $k$ is the perfect closure of a finitely generated field, we have $\CH^i(X)_{\bbZ_\ell}= A^i(X)_{\bbZ_\ell}$ by \cite[Lemma 7.5]{Refined}. So $\ker (\cl^i_X)=\ker (\widetilde{\cl}^i_X)$. If $X$ admits a $c$-decomposition of the diagonal with coefficients in $\bbZ_\ell$, then by Theorem \ref{main nr vanish}, $H^{2c+1}_{c-1,\nr}(X, \bbZ_\ell(c+1))=0$.
\item Again, by Theorem \ref{main nr vanish}, $H^{2c+1}_{c-1,\nr}(X, \bbZ_\ell(c+1))=0$, so $\widetilde{\cl}^{c+1}_X$ is injective. Therefore $\ker(\cl_{\overline{X}}^i)$ is exactly the kernel of $\CH^i(\overline{X})_{\bbZ_\ell} \twoheadrightarrow A^i(\overline{X})_{\bbZ_\ell}$, which is simply $\CH^i(\overline{X})_{\alg}\otimes \bbZ_\ell$ by \cite[Lemma 7.5]{Refined}.
\end{enumerate}
\end{proof}
\subsection{Finite field}
If $k$ is a finite field, there is a lot more to say. Let $X$ be a smooth projective variety over a finite field $k$, then again we have $\CH^i(X)_{\bbZ_\ell}= A^i(X)_{\bbZ_\ell}$ by \cite[Lemma 7.5]{Refined}. \cite[\S 4]{bloch} has shown that $\cl^i_X$, when restricted to the torsion part, factorises as
$$\cl^i_X\colon \CH^i(X)[\ell^\infty]\xrightarrow{\lambda^i_X} \frac{H^{2i-1}(X, \bbQ_\ell/\bbZ_\ell(i))}{N^{i-1}H^{2i-1}(X, \bbQ_\ell(i))}= H^{2i-1}(X, \bbQ_\ell/\bbZ_\ell(i))\xrightarrow{-\delta}H^{2i}(X, \bbZ_\ell(i)),$$
where $\lambda^i_X$ is the Bloch's map and $\delta$ is the Bockstein map. By \cite[Lemma 3.2]{bloch}, we see that $\lambda_X^i$, when restricted to $\ker (\cl^i_X)[\ell^\infty]$, coincides with the transcendental Abel-Jacobi map
$$\lambda_{tr}^i\colon \ker (\cl^i_X)[\ell^\infty]\to H^{2i-1}(X, \bbQ_\ell/\bbZ_\ell(i))$$
as defined in \cite[\S 7]{Refined}.
\begin{lemma}\label{trivial transcendental AJ}
Let $X$ be a smooth projective variety over a finite field $k$, and let $\ell$ be a prime invertible in $k$. Then $\lambda_{tr}^i$ is in fact the zero map.
\end{lemma}
\begin{proof}
By \cite[Proposition 7.16]{Refined}, one has
$$\im(\lambda_{tr}^i)=\frac{N^{i-1}H^{2i-1}(X, \bbQ_\ell/\bbZ_\ell(i))_{\div}}{N^{i-1}H^{2i-1}(X, \bbQ_\ell(i))}$$
where $H^{2i-1}(X, \bbQ_\ell/\bbZ_\ell(i))_{\div}\coloneqq \im(H^{2i-1}(X, \bbQ_\ell(i))\to H^{2i-1}(X, \bbQ_\ell/\bbZ_\ell(i)))$.
Now consider the short exact sequence (\ref{HS SES})
$$0 \to H^{2i-2}(\overline{X}, \bbQ_\ell(i))_G \to H^{2i-1}(X, \bbQ_\ell(i)) \to H^{2i-1}(\overline{X}, \bbQ_\ell(i))^G \to 0.$$
By weight reasons (Proposition \ref{weight}) we see that $H^{2i-2}(\overline{X}, \bbQ_\ell(i))_G$ and $H^{2i-1}(\overline{X}, \bbQ_\ell(i))^G$ are both $0$, hence $H^{2i-1}(X, \bbQ_\ell(i))$ (and thus $H^{2i-1}(X, \bbQ_\ell/\bbZ_\ell(i))_{\div}$) is $0$.
\end{proof}
\begin{theorem}\label{cl^2 inj}
Let $X$ be a smooth projective variety over a finite field $k$, and let $\ell$ be a prime invertible in $k$. Suppose $\overline{X}$ admits a $c$-decomposition of the diagonal with coefficients in $\bbZ_\ell$. Then we have a natural isomorphism
$$\ker(\cl^{c+1}_X)=\ker(\lambda^{c+1}_X)\simeq H^{2c}_{c-2, \nr}(X,\bbQ_\ell / \bbZ_\ell(c+1)).$$
\end{theorem}
\begin{proof}
Note that $X$ admits a rational $c$-decomposition of the diagonal by Proposition \ref{int to rat}. Let $m$ be the smallest positive integer such that $m[\Delta_X]$ admits a $c$-decomposition. As in the proof of Proposition \ref{class map kernel}(a) we see that
$$\ker (\cl^{c+1}_X)=\frac{H^{2c+1}_{c-1,\nr}(X, \bbZ_\ell(c+1))}{H^{2c+1}(X, \bbZ_\ell(c+1))},$$
which is $m$-torsion by Theorem \ref{main nr vanish}. Then Lemma \ref{trivial transcendental AJ} above and \cite[Theorem 7.19]{Refined} give
$$\ker(\cl^{c+1}_X)=\ker(\lambda^{c+1}_X)=\ker(\lambda_{tr}^{c+1})\simeq \frac{H^{2c}_{c-2, \nr}(X,\bbQ_\ell / \bbZ_\ell(c+1))}{G^{c+1}H^{2c}_{c-2, \nr}(X,\bbQ_\ell / \bbZ_\ell(c+1))}$$
(recall the filtration $G^*$ in \S \ref{sec:filtration}, and note that the torsion-free condition of $H^3(X, \bbZ_\ell(2))$ in \cite[Theorem 7.19]{Refined} is satisfied by \cite[Remark 5.14]{Refined}). It remains to prove that $G^{c+1}H^{2c}_{c-2, \nr}(X,\bbQ_\ell / \bbZ_\ell(c+1))=0$. By \cite[Corollary 5.10]{Refined} we know $H^{2c+1}(F_{c+1}X, \bbZ_\ell(c+1))=H^{2c+1}(X, \bbZ_\ell(c+1))$, so Proposition \ref{filtration vanish} actually means $F^{c+1}H^{2c+1}(F_{c-1}X, \bbZ_\ell(c+1))=0$. This implies
$$G^{c+1}H^{2c}(F_{c-1}X, \mu_{\ell^r}^{\otimes (c+1)})=\ker(\delta\colon H^{2c}(F_{c-1}X, \mu_{\ell^r}^{\otimes (c+1)}) \to H^{2c+1}(F_{c-1}X, \bbZ_\ell(c+1)))$$
is the kernel of the Bockstein map for any $r$. Consider the commutative diagram
\[\begin{tikzcd}
	{} & {H^{2c}(F_{c-1}X, \bbZ_\ell(c+1))} & {H^{2c}(F_{c-1}X, \mu_{\ell^r}^{\otimes (c+1)})} & {} \\
	{} & {H^{2c}(F_{c-2}X, \bbZ_\ell(c+1))} & {H^{2c}(F_{c-2}X, \mu_{\ell^r}^{\otimes (c+1)})} & {}
	\arrow["{\times \ell^r}", from=1-1, to=1-2]
	\arrow[from=1-2, to=1-3]
	\arrow[from=1-2, to=2-2]
	\arrow["\delta", from=1-3, to=1-4]
	\arrow[from=1-3, to=2-3]
	\arrow["{\times \ell^r}", from=2-1, to=2-2]
	\arrow[from=2-2, to=2-3]
	\arrow["\delta", from=2-3, to=2-4]
\end{tikzcd}\]
where the rows are the (direct limits of) Bockstein exact sequences. Let $[\alpha]$ be an element of $G^{c+1}H^{2c}_{c-2, \nr}(X,\mu_{\ell^r}^{\otimes (c+1)})$, i.e. the image of some $\alpha\in G^{c+1}H^{2c}(F_{c-1}X, \mu_{\ell^r}^{\otimes (c+1)})$ in $H^{2c}(F_{c-2}X, \mu_{\ell^r}^{\otimes (c+1)})$. Then $\alpha\in \ker \delta$ is the image of some $\beta\in H^{2c}(F_{c-1}X, \bbZ_\ell(c+1))$, implying that $[\alpha]$ is the image of $[\beta]\in H^{2c}_{c-2, \nr}(X, \bbZ_\ell(c+1))$. By Theorem \ref{main nr vanish}, $H^{2c}_{c-2, \nr}(X, \bbZ_\ell(c+1))$ is $m$-torsion, so $[\beta]\in H^{2c}(F_{c-2}X, \bbZ_\ell(c+1))[\ell^{r_0}]$ where $ r_0\coloneqq v_\ell(m)$. Now consider the commutative diagram
\[\begin{tikzcd}
	{H^{2c}(F_{c-2}X, \bbZ_\ell(c+1))} & {H^{2c}(F_{c-2}X, \bbZ_\ell(c+1))} & {H^{2c}(F_{c-2}X, \mu_{\ell^r}^{\otimes (c+1)})} \\
	{H^{2c}(F_{c-2}X, \bbZ_\ell(c+1))} & {H^{2c}(F_{c-2}X, \bbZ_\ell(c+1))} & {H^{2c}(F_{c-2}X, \mu_{\ell^{r+r_0}}^{\otimes (c+1)})}
	\arrow["{\times \ell^r}", from=1-1, to=1-2]
	\arrow["\id", from=1-1, to=2-1]
	\arrow[from=1-2, to=1-3]
	\arrow["{\times \ell^{r_0}}", from=1-2, to=2-2]
	\arrow[from=1-3, to=2-3]
	\arrow["{\times \ell^{r+r_0}}", from=2-1, to=2-2]
	\arrow[from=2-2, to=2-3]
\end{tikzcd}.\]
Since $\ell^{r_0}[\beta]=0$, we see that $[\alpha]=0\in H^{2c}(F_{c-2}X, \mu_{\ell^{r+r_0}}^{\otimes (c+1)})$. Taking direct limit gives $G^{c+1}H^{2c}_{c-2, \nr}(X,\bbQ_\ell / \bbZ_\ell(c+1))=0$.
\end{proof}
\begin{remark}
\begin{enumerate}[label=(\alph*)]
\item In fact, Proposition \ref{filtration vanish} implies $H^{2c+1}_{c-1,\nr}(X, \bbZ_\ell(c+1))/H^{2c+1}(X, \bbZ_\ell(c+1))=H^{2c+1}_{c-1,\nr}(X, \bbZ_\ell(c+1))$, so we actually obtained an isomorphism
$$H^{2c}_{c-2, \nr}(X,\bbQ_\ell / \bbZ_\ell(c+1)) \xrightarrow{\sim} H^{2c+1}_{c-1,\nr}(X, \bbZ_\ell(c+1)).$$
In \cite[Corollary 3.19]{higher chow}, Kok and Zhou established a long exact sequence
$$\cdots \to H^i_{j, \nr}(X, \bbQ_\ell(n))\to H^i_{j, \nr}(X, \bbQ_\ell/\bbZ_\ell(n))\to H^{i+1}_{j+1, \nr}(X, \bbZ_\ell(n))\to \cdots$$
for algebraic scheme $X$ defined over a field $k$ containing all $\ell$-power roots of unity. While our finite field $k$ does not necessarily contain all $\ell$-power roots of unity, their proof specifically works for any field if $n=i-j-1$, by taking direct limit in \cite[Proposition 3.16]{higher chow}. This is exactly our case, so we have a very short alternate proof of the isomorphism by noticing that a rational $c$-decomposition of the diagonal of $X$ gives, by Theorem \ref{main nr vanish}, that
$$H^{2c}_{c-2, \nr}(X,\bbQ_\ell(c+1))=H^{2c+1}_{c-1,\nr}(X, \bbQ_\ell(c+1))=0.$$
\item In particular, for $c=1$, i.e. $\overline{X}$ admits a decomposition of the diagonal with coefficients in $\bbZ_\ell$ (e.g. if $\overline{X}$ is retract rational), we see that $\cl^2_X\colon \CH^2(X)_{\bbZ_\ell}\hookrightarrow H^4(X, \bbZ_\ell(2))$ is injective. In fact, in this case, the proof in Theorem \ref{cl^2 inj} simplifies to the argument that if $H^3_{\nr}(X, \bbZ_\ell(2))$ is torsion, $\ker(\cl^2_X)$ is also torsion, and $\ker(\cl^2_X)=\ker(\lambda^2_{tr})=0$ using Lemma \ref{trivial transcendental AJ}. So the injectivity only rely on the fact that $X$ admits a rational decomposition of the diagonal.
\end{enumerate}
\end{remark}

\section{Galois Descent of Chow Groups}\label{galois descent of chow groups}
Let $X$ be a smooth projective variety over a finite field $k$, and $\ell$ be a prime invertible in $k$. Suppose $\overline{X}$ admits a $c$-decomposition of the diagonal with coefficients in $\bbZ_\ell$. Our goal in this section is to investigate the base change map
$$\CH^{c+1}(X)_{\bbZ_\ell}\to \CH^{c+1}(\overline{X})^G_{\bbZ_\ell}.$$
\subsection{Kernel of base change}
In order to proceed, we first investigate on the algebraically trivial cycles $\CH^{c+1}(\overline{X})_{\alg}$. In \cite{Fumiaki}, Scavia and Suzuki have constructed the $\ell$-adic Walker Abel-Jacobi map
$$\lambda^i_a\colon \CH^i(X)_{\overline{\alg}}\otimes \bbZ_\ell \to \left(N^{i-1}H^{2i-1}(\overline{X}, \bbZ_\ell(i)) \right)_G.$$
Here $\CH^i(X)_{\overline{\alg}}\coloneqq \{z\in\CH^i(X)\mid \overline{z}\in \CH^i(\overline{X})_{\alg}\}$ denotes the cycles $z\in \CH^i(X)$ which become algebraically trivial over $\overline{k}$. In our situation, the Walker Abel-Jacobi map coincides with Jannsen's Abel-Jacobi map in \cite{jannsen aj}, i.e. we have a commutative diagram
\[\begin{tikzcd}
	&& {\CH^i(X)_{\overline{\alg}}\otimes \bbZ_\ell} & {\left(\CH^i(\overline{X})_{\alg}\otimes \bbZ_\ell\right)^G} & \\
	0 & {H^{2i-1}(\overline{X}, \bbZ_\ell(i))_G} & {H^{2i}(X, \bbZ_\ell(i))} & {H^{2i}(\overline{X}, \bbZ_\ell(i))^G} & 0
	\arrow[from=1-3, to=1-4]
	\arrow["{\lambda_a^i}"', from=1-3, to=2-2]
	\arrow["{\cl^i_X}", from=1-3, to=2-3]
	\arrow["{\cl^i_{\overline{X}}=0}", from=1-4, to=2-4]
	\arrow[from=2-1, to=2-2]
	\arrow[from=2-2, to=2-3]
	\arrow[from=2-3, to=2-4]
	\arrow[from=2-4, to=2-5]
\end{tikzcd}\]
where the bottom row is the short exact sequence (\ref{HS SES}).
\begin{proposition}\label{alg}
Let $X$ be a smooth projective variety over a finite field $k$, and $\ell$ be a prime invertible in $k$. Suppose $\overline{X}$ admits a $c$-decomposition of the diagonal with coefficients in $\bbZ_\ell$. Then there is a short exact sequence
$$0\to H^{2c}_{c-2, \nr}(X,\bbQ_\ell / \bbZ_\ell(c+1)) \to \CH^{c+1}(X)_{\overline{\alg}}\otimes \bbZ_\ell \xrightarrow{\lambda^{c+1}_a} H^{2c+1}(\overline{X}, \bbZ_\ell(c+1))_G\to 0.$$
\end{proposition}
\begin{proof}
Note that for any $z\in \ker(\cl^{c+1}_X)$, $\overline{z}\in \ker(\cl_{\overline{X}}^{c+1})\simeq \CH^{c+1}(\overline{X})_{\alg}\otimes \bbZ_\ell$ by Proposition \ref{class map kernel}, so $z\in \CH^{c+1}(X)_{\overline{\alg}}\otimes \bbZ_\ell$. So the injectivity of $H^{2c+1}(\overline{X}, \bbZ_\ell(c+1))_G \to H^{2c+2}(X, \bbZ_\ell(c+1))$ (Proposition \ref{HS SES + H^1(G)=_G}) gives $\ker(\lambda^{c+1}_a)=\ker(\cl^{c+1}_X)$. This kernel is exactly $H^{2c}_{c-2, \nr}(X,\bbQ_\ell / \bbZ_\ell(c+1))$ by Theorem \ref{cl^2 inj}.

To show the surjectivity of $\lambda^{c+1}_a$, let $\alpha \in H^{2c+1}(\overline{X}, \bbZ_\ell(c+1))_G$, then by Proposition \ref{lifting to algebraic class}, its image in $H^{2c+2}(X, \bbZ_\ell(c+1))$ is equal to $\cl(z)$ for some $z\in \CH^{c+1}(X)_{\bbZ_\ell}$. Since the image of $\alpha$ vanishes in $H^{2c+2}(\overline{X}, \bbZ_\ell(c+1))^G$, so does $\cl(z)$, which means $\overline{z}\in \ker(\cl_{\overline{X}}^{c+1})\simeq \CH^{c+1}(\overline{X})_{\alg}\otimes \bbZ_\ell$ by Proposition \ref{class map kernel}. So $z\in \CH^{c+1}(X)_{\overline{\alg}}\otimes \bbZ_\ell$, implying $\lambda^{c+1}_a$ is surjective.

\end{proof}
\begin{corollary}\label{alg explicit}
Under the same conditions as in Proposition \ref{alg}, $\lambda^{c+1}_a$ induces a natural isomorphism
$$ (\CH^{c+1}(\overline{X})_{\alg}\otimes \bbZ_\ell)^G\simeq H^{2c+1}(\overline{X}, \bbZ_\ell(c+1))_G.$$
Consequentially, we have
$$\CH^{c+1}(X)_{\overline{\alg}}\otimes \bbZ_\ell\twoheadrightarrow (\CH^{c+1}(\overline{X})_{\alg}\otimes \bbZ_\ell)^G.$$
\end{corollary}
\begin{proof}
From Proposition \ref{int to rat}, there exists some $X_0\coloneqq X_{k_0}$ admitting a $c$-decomposition of the diagonal with coefficients in $\bbZ_\ell$, where $k_0/k$ is a finite field extension, $k_0\subset \overline{k}$. So we can write
$$\CH^{c+1}(\overline{X})_{\alg}\otimes \bbZ_\ell\simeq \varinjlim_{k'/k_0}\CH^{c+1}(X_{k'})_{\overline{\alg}}\otimes \bbZ_\ell$$
where the direct limit runs through finite field extensions $k'/k_0$, which implies that $X_{k'}$ admits a $c$-decomposition of the diagonal with coefficients in $\bbZ_\ell$. Next, by Theorem \ref{main nr vanish} we see that $H^{2c}_{c-2, \nr}(X_{k'},\bbQ_\ell / \bbZ_\ell(c+1))=0$, so Proposition \ref{alg} gives $\CH^{c+1}(X_{k'})_{\overline{\alg}}\otimes \bbZ_\ell\simeq H^{2c+1}(\overline{X}, \bbZ_\ell(c+1))_{G'}$ for each $k'$. Taking direct limit of discrete $G$-modules commute with taking group invariants, so
\begin{align*}
(\CH^{c+1}(\overline{X})_{\alg}\otimes \bbZ_\ell)^G & \simeq \varinjlim_{k'/k_0} \left(\CH^{c+1}(X_{k'})_{\overline{\alg}}\otimes \bbZ_\ell\right)^{G/G'} \\
& \simeq \varinjlim_{k'/k_0} \left(H^{2c+1}(\overline{X}, \bbZ_\ell(c+1))_{G'}\right)^{G/G'}\\
& \simeq H^{2c+1}(\overline{X}, \bbZ_\ell(c+1))_G
\end{align*}
where the last equality is by corollary \ref{base change 3}.

Now the surjection $\lambda_a^{c+1}$ in Proposition \ref{alg} fits into the commutative diagram
\[\begin{tikzcd}
	{\CH^{c+1}(X)_{\overline{\alg}}\otimes \bbZ_\ell} & { (\CH^{c+1}(\overline{X})_{\alg}\otimes \bbZ_\ell)^G} \\
	& {H^{2c+1}(\overline{X}, \bbZ_\ell(c+1))_G }
	\arrow["\overline{(\cdot)}", from=1-1, to=1-2]
	\arrow["\lambda_a^{c+1}"', two heads, from=1-1, to=2-2]
	\arrow["\simeq", from=1-2, to=2-2]
\end{tikzcd},\]
implying that the base change map is surjective.
\end{proof}
What we have shown is that the exact sequence in Proposition \ref{alg} can be rewritten as
\begin{align}\label{alg cycles}
0\to H^{2c}_{c-2, \nr}(X,\bbQ_\ell / \bbZ_\ell(c+1)) \to \CH^{c+1}(X)_{\overline{\alg}}\otimes \bbZ_\ell \xrightarrow{\overline{(\cdot)}} (\CH^{c+1}(\overline{X})_{\alg}\otimes \bbZ_\ell)^G\to 0.
\end{align}
\begin{remark}
When $c=1$, i.e. $\overline{X}$ admits a decomposition of the diagonal with coefficients in $\bbZ_\ell$, this result aligns with \cite[Theorem 1.2]{Fumiaki}. Note that their proof is based on \cite[Theorem 6.8]{CTK13} (see \S \ref{CTK}) and our proof is a new proof.
\end{remark}
For general $c$, this gives the following.
\begin{theorem}\label{main kernel}
Let $X$ be a smooth projective variety over a finite field $k$, and $\ell$ be a prime invertible in $k$. Suppose $\overline{X}$ admits a $c$-decomposition of the diagonal with coefficients in $\bbZ_\ell$. Then there is a natural isomorphism
$$\ker(\CH^{c+1}(X)_{\bbZ_\ell}\to \CH^{c+1}(\overline{X})_{\bbZ_\ell})\simeq H^{2c}_{c-2, \nr}(X,\bbQ_\ell / \bbZ_\ell(c+1)).$$
\end{theorem}
\begin{proof}
Notice that $\ker(\CH^{c+1}(X)_{\bbZ_\ell}\to \CH^{c+1}(\overline{X})_{\bbZ_\ell})\subset \CH^{c+1}(X)_{\overline{\alg}}\otimes \bbZ_\ell$, so the short exact sequence (\ref{alg cycles}) gives
\begin{align*}
\ker(\CH^{c+1}(X)_{\bbZ_\ell}\to \CH^{c+1}(\overline{X})_{\bbZ_\ell}) &= \ker\left(\CH^{c+1}(X)_{\overline{\alg}}\otimes \bbZ_\ell\to (\CH^{c+1}(\overline{X})_{\alg}\otimes \bbZ_\ell)^G\right)\\
&\simeq  H^{2c}_{c-2, \nr}(X,\bbQ_\ell / \bbZ_\ell(c+1)).
\end{align*}
\end{proof}
\begin{remark}
\begin{enumerate}[label=(\alph*)]
\item In particular, we see that $\ker(\CH^{c+1}(X)_{\bbZ_\ell}\to \CH^{c+1}(\overline{X})_{\bbZ_\ell})$ is torsion. This means
$$\ker(\CH^{c+1}(X)_{\bbZ_\ell}\to \CH^{c+1}(\overline{X})_{\bbZ_\ell})\simeq \ker(\CH^{c+1}(X)\to \CH^{c+1}(\overline{X}))[\ell^\infty],$$
recovering our formulation in Theorem \ref{intro kernel}. One can also directly see that the kernel is torsion with a norm argument. 
\item For $c=1$, this gives $\ker(\CH^2(X)_{\bbZ_\ell}\to \CH^2(\overline{X})_{\bbZ_\ell})=0$. This is a direct consequence of \cite[Theorem 6.8]{CTK13}, see \S \ref{CTK} below.
\item For $c=2$, this gives $\ker(\CH^3(X)_{\bbZ_\ell}\to \CH^3(\overline{X})_{\bbZ_\ell})=H^4_{\nr}(X,\bbQ_\ell / \bbZ_\ell(3))$, which goes back to the traditional unramified cohomology.
\end{enumerate}
\end{remark}

\subsection{Cokernel of base change}
Before turning to the cokernel, we shall need some more observation on $\CH^{c+1}(\overline{X})_{\alg}$.
\begin{lemma}\label{alg cycle torsion}
Let $X$ be an equi-dimensional algebraic scheme over a finite field $k$ with absolute Galois group $G$, and $\ell$ be a prime invertible in $k$. Then for any $i$, we have
$$H^1(G, \CH^i(\overline{X})_{\alg}\otimes \bbZ_\ell)\simeq (\CH^i(\overline{X})_{\alg}\otimes \bbZ_\ell)_G.$$
\end{lemma}
\begin{proof}
As in the proof of Proposition \ref{HS SES + H^1(G)=_G}, it suffices to see that $\CH^i(\overline{X})_{\alg}\otimes \bbZ_\ell$ is a (discrete) torsion $G$-module. If $z\in \CH^i(\overline{X})_{\alg}$, there exists a smooth projective curve $C$ over $\overline{k}$ and cycle $\Gamma$ on $\overline{X}\times C$ such that $z=\Gamma^*([a]-[b])$ for two points $a,b\in C$. Now $[a]-[b]$ lives in $\Pic^0(C)(k')$ for some finite subfield $k'$ of $\overline{k}$. Since $\Pic^0(C)(k')$ is finite, $[a]-[b]$ must be torsion and so is $z$.
\end{proof}
\begin{proposition}\label{CH_G=0}
Let $X$ be a smooth projective variety over a finite field $k$ with absolute Galois group $G$, and $\ell$ be a prime invertible in $k$. Suppose $\overline{X}$ admits a $c$-decomposition of the diagonal with coefficients in $\bbZ_\ell$. Then
$$(\CH^{c+1}(\overline{X})_{\alg}\otimes \bbZ_\ell)_G=0.$$
\end{proposition}
\begin{proof}
We apply the same strategy as in the proof of Proposition \ref{lifting to algebraic class} on Chow groups. Let $m[\Delta_{\overline{X}}]= \Gamma_0 + \Gamma_1 + \cdots + \Gamma_{c-1} + \Gamma'$ be the $c$-decomposition of the diagonal with coefficients in $\bbZ_\ell$ for some $m$ coprime to $\ell$. By dimension reasons, we see that $m\cdot \id=(\Gamma')^*$ on $\CH^{c+1}(\overline{X})$. Now we write $\Gamma'=\sum_{i\in I}a_i[Z_i]$ as a finite linear combination of prime cycles. Write $D'_i\coloneqq \pr_1(Z_i)$, then $D'_i\subset \overline{X}$ is of codimension at least $c$. Consider a prime-to-$\ell$ alteration $\tau'_i\colon \widetilde{D'_i}\to D'_i$, and construct $\widetilde{Z_i}\coloneqq \overline{((\tau'_i)\times \id)^{-1}\{\eta_{Z_i}\}}\subseteq \widetilde{D'_i}\times X$ to obtain
$$(\tau'_i\times \id)_*[\widetilde{Z_i}]=\deg(\tau'_i)[Z_i]$$
where $\deg(\tau'_i)$ is invertible in $\bbZ_\ell$. Take $\widetilde{D_i}\coloneqq \coprod_{\sigma\in \Gal(k'/k)}\sigma \widetilde{D'_i}$ and $\tau_i\coloneqq \coprod_{\sigma\in \Gal(k'/k)}\sigma\tau'_i$ where $k'$ is a finite field extension of $k$ such that $\widetilde{D'_i}$ is well-defined over $k'$. Then $\widetilde{Z_i}\subset \widetilde{D_i}\times \overline{X}$, and we see that $[Z_i]^*$ factorises as
$$[Z_i]^*\colon \CH^{c+1}(\overline{X})_{\bbZ_\ell} \xrightarrow{\frac{1}{\deg(\tau'_i)}[\widetilde{Z_i}]^*} \CH^{c+1-c_i}(\widetilde{D_i})_{\bbZ_\ell}\xrightarrow{(\tau_i)_*}\CH^{c+1}(\overline{X})_{\bbZ_\ell}$$
where $c_i=\dim \overline{X} -\dim \widetilde{D_i} = \codim_{\overline{X}}(D_i)\geq c$. If $c_i\geq c+2$, then $\CH^{c+1-c_i}(\widetilde{D_i})_{\bbZ_\ell}$ vanishes. Let $I'\coloneqq \{i\in I\mid c_i=c\}$ and $I''\coloneqq \{i\in I\mid c_i=c+1\}$, then we obtain the factorisation
$$m\cdot \id=(\Gamma')^*\colon \CH^{c+1}(\overline{X})_{\bbZ_\ell} \to \left(\bigoplus_{i\in I'} \CH^1(\widetilde{D_i})_{\bbZ_\ell}\right)\oplus \left(\bigoplus_{i\in I''} \CH^0(\widetilde{D_i})_{\bbZ_\ell}\right)\xrightarrow{\tau_*} \CH^{c+1}(\overline{X})_{\bbZ_\ell}$$
where the first map is (the sum of) correspondence pullback and the second map is (the sum of) proper pushforward. Now correspondence pullback respects algebraical triviality, so we obtain
$$m\cdot \id=(\Gamma')^*\colon \CH^{c+1}(\overline{X})_{\alg}\otimes \bbZ_\ell \to \bigoplus_{i\in I'} \CH^1(\widetilde{D_i})_{\alg}\otimes \bbZ_\ell \to \CH^{c+1}(\overline{X})_{\alg}\otimes \bbZ_\ell$$
because $\CH^0(\widetilde{D_i})_{\alg}=0$. By our construction of $\tau$, together with $m$ being invertible in $\bbZ_\ell$, $\tau_*$ is a $G$-equivariant surjective proper pushforward. Since taking group coinvariants is right exact, we have a surjection
$$\bigoplus_{i\in I'} (\CH^1(\widetilde{D_i})_{\alg}\otimes \bbZ_\ell)_G \twoheadrightarrow (\CH^{c+1}(\overline{X})_{\alg}\otimes \bbZ_\ell)_G$$
induced by $\tau_*$. It remains to notice that $\CH^1(\widetilde{D_i})_{\alg}=\Pic^0(\widetilde{D_i})$ is an abelian variety, and Lang's theorem for abelian varieties (cf. \cite{Lang}) asserts that
$$(\CH^1(\widetilde{D_i})_{\alg}\otimes \bbZ_\ell)_G=(\Pic^0(\widetilde{D_i})\otimes \bbZ_\ell)_G=0.$$
Therefore the surjection implies $(\CH^{c+1}(\overline{X})_{\alg}\otimes \bbZ_\ell)_G=0$.
\end{proof}
\begin{corollary}\label{CH^G to A^G surjective}
Under the same conditions as in Proposition \ref{CH_G=0}, write $A^{c+1}(\overline{X})_{\bbZ_\ell}\coloneqq (\CH^{c+1}(\overline{X})/\sim_{\alg})\otimes \bbZ_\ell$. Then the natural map
$$\CH^{c+1}(\overline{X})_{\bbZ_\ell}^G\twoheadrightarrow A^{c+1}(\overline{X})_{\bbZ_\ell}^G$$
is surjective.
\end{corollary}
\begin{proof}
Consider the short exact sequence
$$0\to \CH^{c+1}(\overline{X})_{\alg}\otimes \bbZ_\ell\to \CH^{c+1}(\overline{X})_{\bbZ_\ell}\to A^{c+1}(\overline{X})_{ \bbZ_\ell}\to 0,$$
which, after taking $G$-invariants, gives the exact sequence
$$0\to (\CH^{c+1}(\overline{X})_{\alg}\otimes \bbZ_\ell)^G\to \CH^{c+1}(\overline{X})_{\bbZ_\ell}^G\to A^{c+1}(\overline{X})_{\bbZ_\ell}^G\to H^1(G, \CH^{c+1}(\overline{X})_{\alg}\otimes \bbZ_\ell).$$
Since Proposition \ref{CH_G=0} and Lemma \ref{alg cycle torsion} give $H^1(G, \CH^{c+1}(\overline{X})_{\alg}\otimes \bbZ_\ell)=0$, this is in fact a short exact sequence
$$0\to (\CH^{c+1}(\overline{X})_{\alg}\otimes \bbZ_\ell)^G\to \CH^{c+1}(\overline{X})_{\bbZ_\ell}^G\to A^{c+1}(\overline{X})_{\bbZ_\ell}^G\to 0.$$
\end{proof}

For the cokernel of $\CH^{c+1}(X)_{\bbZ_\ell}\to \CH^{c+1}(\overline{X})^G_{\bbZ_\ell}$, we first observe the base changed version of Proposition \ref{class map cokernel}.
\begin{proposition}\label{base changed class map}
Let $X$ be a smooth projective variety over a finite field $k$, and $\ell$ be a prime invertible in $k$. Suppose $\overline{X}$ admits a $c$-decomposition of the diagonal with coefficients in $\bbZ_\ell$. Then there is a natural isomorphism
$$\coker \left(\overline{\cl^{c+1}_X}\colon \CH^{c+1}(X)_{\bbZ_\ell}\to H^{2c+2}(\overline{X}, \bbZ_\ell(c+1))^G\right)[\ell^{\infty}]\simeq H^{2c+1}_{c-1,\nr}(X, \bbQ_\ell/\bbZ_\ell(c+1)).$$
\end{proposition}
\begin{proof}
We claim that the base change map $f\colon H^{2c+2}(X, \bbZ_\ell(c+1))\to H^{2c+2}(\overline{X}, \bbZ_\ell(c+1))^G$ induces an isomorphism on the cokernels
$$[f]\colon\frac{H^{2c+2}(X, \bbZ_\ell(c+1))}{\im(\cl^{c+1}_X)}\xrightarrow{\sim}\frac{H^{2c+2}(\overline{X}, \bbZ_\ell(c+1))^G}{\im(f\circ \cl^{c+1}_X)}.$$
If the above holds, then combining with Proposition \ref{class map cokernel} gives the conclusion
$$H^{2c+1}_{c-1,\nr}(X, \bbQ_\ell / \bbZ_\ell(c+1))\simeq \coker(\cl^{c+1}_X)[\ell^\infty] \xrightarrow{\sim}\coker(\overline{\cl^{c+1}_X})[\ell^\infty].$$
Recall that $f$ fits into the short exact sequence (\ref{HS SES})
$$0\to H^{2c+1}(\overline{X}, \bbZ_\ell(c+1))_G\to H^{2c+2}(X, \bbZ_\ell(c+1))\xrightarrow{f} H^{2c+2}(\overline{X}, \bbZ_\ell(c+1))^G \to 0.$$
The surjectivity of $f$ implies the surjectivity of $[f]$. Injectivity of $[f]$ follows from Proposition \ref{lifting to algebraic class}: let $\alpha\in H^{2c+2}(X, \bbZ_\ell(c+1))$ be a class such that $[f](\alpha)=0$, i.e. $f(\alpha)=f(\cl(\beta))$ for some $\beta \in \CH^{c+1}(X)_{\bbZ_\ell}$. Then $f(\alpha - \cl(\beta))=0\in H^{2c+2}(\overline{X}, \bbZ_\ell(c+1))^G$, which means $\alpha - \cl(\beta)$ comes from $H^{2c+1}(\overline{X}, \bbZ_\ell(c+1))_G$. By Proposition \ref{lifting to algebraic class}, $\alpha - \cl(\beta)$ is algebraic, hence so is $\alpha$. So $[f]$ is injective.
\end{proof}
We are now ready to prove the following theorem.
\begin{theorem}\label{main cokernel}
Let $X$ be a smooth projective variety over a finite field $k$, and $\ell$ be a prime invertible in $k$. Suppose $\overline{X}$ admits a $c$-decomposition of the diagonal with coefficients in $\bbZ_\ell$. Then there is a natural isomorphism
$$\coker (\CH^{c+1}(X)_{\bbZ_\ell}\to \CH^{c+1}(\overline{X})^G_{\bbZ_\ell})\simeq H^{2c+1}_{c-1,\nr}(X, \bbQ_\ell/\bbZ_\ell(c+1)).$$
\end{theorem}
\begin{proof}
Note that for any $i$, $\coker (\CH^i(X)_{\bbZ_\ell}\to \CH^i(\overline{X})^G_{\bbZ_\ell})$ is torsion. Indeed, any $z\in \CH^i(\overline{X})$ lives in $\CH^i(X_{k'})$ for some finite field extension $k'/k$. Consider the push and pull
$$\CH^i(X_{k'}) \to \CH^i(X)\to \CH^i(\overline{X})^G$$
where the first map is the proper pushforward of Chow groups induced by $X_{k'}\to X$. Then for $z\in \CH^i(X_{k'})_{\bbZ_\ell}^{\Gal(k'/k)}$, its image under the above map is simply $[k'\colon k]z$. Hence $[k'\colon k]z$ comes from $\CH^i(X)$, implying $\coker (\CH^i(X)_{\bbZ_\ell}\to \CH^i(\overline{X})^G_{\bbZ_\ell})$ is torsion.

Now consider the commutative diagram
\[\begin{tikzcd}
	{\CH^{c+1}(X)_{\bbZ_\ell}} & {\CH^{c+1}(\overline{X})^G_{\bbZ_\ell}} \\
	{H^{2c+2}(X, \bbZ_\ell(c+1))} & {H^{2c+2}(\overline{X}, \bbZ_\ell(c+1))^G}
	\arrow["{\overline{(\cdot)}}", from=1-1, to=1-2]
	\arrow["{\cl^{c+1}_X}", from=1-1, to=2-1]
	\arrow["{\cl^{c+1}_{\overline{X}}}"', from=1-2, to=2-2]
	\arrow["{\overline{(\cdot)}}", from=2-1, to=2-2]
\end{tikzcd}.\]
Since $\coker (\CH^i(X)_{\bbZ_\ell}\to \CH^i(\overline{X})^G_{\bbZ_\ell})$ is torsion, the class map $\cl^{c+1}_{\overline{X}}$ induces a well-defined map
\begin{align*}
\left[\cl^{c+1}_{\overline{X}}\right]\colon & \coker (\CH^{c+1}(X)_{\bbZ_\ell}\xrightarrow{\overline{(\cdot)}} \CH^{c+1}(\overline{X})^G_{\bbZ_\ell}) \\
& \to \coker \left(\CH^{c+1}(X)_{\bbZ_\ell}\xrightarrow{\cl^{c+1}_{\overline{X}}(\overline{\cdot})=\overline{\cl^{c+1}_X}} H^{2c+2}(\overline{X}, \bbZ_\ell(c+1))^G\right)[\ell^{\infty}].
\end{align*}

Let us show that $\left[\cl^{c+1}_{\overline{X}}\right]$ is an isomorphism, which by Proposition \ref{base changed class map} above will imply our desired theorem. Suppose $\left[ \alpha \right] \in \ker \left[\cl^{c+1}_{\overline{X}}\right]$, so $\cl^{c+1}_{\overline{X}}(\alpha)=\cl^{c+1}_{\overline{X}}(\overline{\beta})$ for some $\beta\in \CH^{c+1}(X)_{\bbZ_\ell}$. Then
$$\alpha-\overline{\beta} \in \ker(\cl^{c+1}_{\overline{X}})\cap \CH^{c+1}(\overline{X})_{\bbZ_\ell}^G=(\CH^{c+1}(\overline{X})_{\alg}\otimes \bbZ_\ell)^G$$
by Proposition \ref{class map kernel}. From Corollary \ref{alg explicit}, there exists a lift $\alpha'\in \CH^{c+1}(X)_{\bbZ_\ell}$ of $\alpha-\overline{\beta}$. So $\alpha = \overline{\alpha'}+\overline{\beta}$ is trivial in $\coker (\CH^i(X)_{\bbZ_\ell}\to \CH^i(\overline{X})^G_{\bbZ_\ell})$. This proves the injectivity of $\left[\cl^{c+1}_{\overline{X}}\right]$.

On the other hand, suppose $\left[ \gamma \right] \in \coker \left(\CH^{c+1}(X)_{\bbZ_\ell}\to H^{2c+2}(\overline{X}, \bbZ_\ell(c+1))^G\right)[\ell^{\infty}]$. Proposition \ref{class map cokernel} gives $\left[ \gamma \right] \in \coker(\cl^{c+1}_{\overline{X}})[\ell^{\infty}]=0$, so $\gamma=\cl(z)$ for some $z\in \CH^{c+1}(\overline{X})_{ \bbZ_\ell}$. Now we recall from the proof of Proposition \ref{class map kernel} that $\ker(\widetilde{\cl}_{\overline{X}}^{c+1})=0$, so $\cl(z)$ being Galois-invariant implies the image of $z$ in $A^{c+1}(\overline{X})_{ \bbZ_\ell}$ is Galois-invariant. Corollary \ref{CH^G to A^G surjective} implies that one can lift from $A^{c+1}(\overline{X})_{ \bbZ_\ell}^G$ to $\CH^{c+1}(\overline{X})_{ \bbZ_\ell}^G$, so $z\sim_{\alg}z'$ for some $z'\in \CH^{c+1}(\overline{X})_{ \bbZ_\ell}^G$. Therefore $\gamma=\cl(z')$, i.e. $z'$ is a lift of $\gamma$ under the map $\left[\cl^{c+1}_{\overline{X}}\right]$. This proves the surjectivity of $\left[\cl^{c+1}_{\overline{X}}\right]$ and we are done.
\end{proof}
\begin{remark}
Again, since $\coker (\CH^{c+1}(X)_{\bbZ_\ell}\to \CH^{c+1}(\overline{X})^G_{\bbZ_\ell})$ is torsion, we have
$$\coker (\CH^{c+1}(X)_{\bbZ_\ell}\to \CH^{c+1}(\overline{X})^G_{\bbZ_\ell})=\coker (\CH^{c+1}(X)\to \CH^{c+1}(\overline{X})^G)[\ell^\infty],$$
recovering our formulation in Theorem \ref{intro cokernel}
\end{remark}
\subsection{Special cases for small \textit{c}}\label{CTK}
When $c=1$, the $c$-decomposition of the diagonal becomes our familiar decomposition of the diagonal. Recollecting theorems \ref{main kernel} and \ref{main cokernel}, we obtain the following.
\begin{corollary}\label{main c=1}
Let $X$ be a smooth projective variety over a finite field $k$, and $\ell$ be a prime invertible in $k$. If $\overline{X}$ admits a decomposition of the diagonal with coefficients in $\bbZ_\ell$ (i.e. $\Tor(\overline{X})<\infty$ is coprime to $\ell$), then the base change map
$$\CH^2(X)_{\bbZ_\ell}\hookrightarrow \CH^2(\overline{X})^G_{\bbZ_\ell}$$
is injective, and its cokernel is $H^3_{\nr}(X, \bbQ_\ell/\bbZ_\ell(2))$.
\end{corollary}
In the special case where $\overline{X}$ is rational, this aligns with \cite[Theorem 2.1]{Pirutka}. Her proof relied on \cite{Kahn}. When $k$ is a finite field, Colliot-Th\'el\`ene and Kahn spelled it out in \cite[Theorem 6.8]{CTK13} as follows: for any smooth projective geometrically integral variety $X$ over a finite field $k$ and $\ell$ a prime invertible in $k$, there is an exact sequence
\begin{align*}
0 & \to \ker(\CH^2(X) \to \CH^2(\overline{X})^G)[\ell^\infty] \to \left(H^3(\overline{X}, \bbZ_\ell(2))[\ell^\infty]\right)_G \\
& \to \ker\left(H^3_{\rm{nr}}(X, \bbQ_\ell / \bbZ_\ell(2)) \to H^3_{\rm{nr}}(\overline{X}, \bbQ_\ell / \bbZ_\ell(2))\right) \\
& \to \coker (\CH^2(X)\to \CH^2(\overline X)^G)[\ell^\infty] \to 0.
\end{align*}
If $\overline{X}$ admits a decomposition of the diagonal with coefficients in $\bbZ_\ell$, then by Theorem \ref{main nr vanish} and Proposition \ref{torsion free} we have $H^3(\overline{X}, \bbZ_\ell(2))[\ell^\infty]=H^3_{\rm{nr}}(\overline{X}, \bbQ_\ell / \bbZ_\ell(2))=0$, which implies our result. This means we avoided computing spectral sequences of \'etale motivic cohomology, which is the main ingredient in \cite{Kahn} (and thus \cite[Theorem 6.8]{CTK13}).

Another interesting implication is the case when $c=2$. Theorem \ref{cl^2 inj} and \ref{main kernel} imply the following.
\begin{corollary}\label{main c=2}
Let $X$ be a smooth projective variety over a finite field $k$, and $\ell$ be a prime invertible in $k$. If $\overline{X}$ admits a prime-to-$\ell$ $2$-decomposition of the diagonal, then the following are equivalent:
\begin{enumerate}
\item $H^4_{\nr}(X, \bbQ_\ell/\bbZ_\ell(3))\neq 0$
\item The cycle class map $\cl^3_X\colon \CH^3(X)_{\bbZ_\ell}\to H^6(X, \bbZ_\ell(3))$ is not injective.
\item Bloch's map $\lambda^3_X\colon \CH^3(X)[\ell^\infty]\to H^5(X, \bbQ_\ell/\bbZ_\ell(3))$ is not injective.
\item There exists a non-trivial $\ell$-primary torsion cycle $z\in \CH^3(X)$ such that $\overline{z}=0\in \CH^3(\overline{X})$.
\end{enumerate}
\end{corollary}

\end{document}